\documentclass[12pt]{article}
\usepackage{amsmath,amssymb,amsthm,array,booktabs}
\usepackage[margin=1in]{geometry}
\usepackage{graphicx}
\usepackage{epstopdf}
\usepackage{needspace}
\usepackage[hidelinks]{hyperref}

\newcommand{\ceil}[1]{\left\lceil #1\right\rceil}
\DeclareMathOperator{\diam}{diam}
\DeclareMathOperator{\dist}{dist}
\DeclareMathOperator{\dv}{dv}

\newtheorem{theorem}{Theorem}
\newtheorem{lemma}{Lemma}
\newtheorem{proposition}{Proposition}
\newcounter{comparison}

\makeatletter
\renewcommand\paragraph{\@startsection{paragraph}{4}{\z@}%
  {-1.25ex \@plus -.5ex \@minus -.2ex}{.6ex}{\normalfont\normalsize\bfseries}}
\makeatother

\title{Extremal results for $k$-connected graphs in which every edge or every vertex lies on an $s$-cycle}
\author{Xingzhi Zhan\thanks{E-mail address: \texttt{zhan@math.ecnu.edu.cn}}\\
\small Department of Mathematics, East China Normal University, Shanghai 200241, China}
\date{}

\begin{document}
\maketitle

\begin{abstract}
For $k$-connected graphs of order $n$, we determine the minimum size and maximum diameter
under two separate requirements. The first requires every edge to lie on a cycle of prescribed length,
and the second requires every vertex to do so. For each of the four extremal problems, we identify the parameter triples
for which the extremal graph is unique.
\end{abstract}


\vskip 8mm

\section{Introduction}

We consider finite simple graphs and use standard terminology and notation from \cite{1} and \cite{5}. The {\it order} of a graph is its number of vertices, and the
{\it size} is its number of edges. We denote by $|G|$ and $e(G)$ the order and size of a graph $G$, respectively.
An $s$-cycle is a cycle of length $s$. For graphs we will use equality up to isomorphism, so $G=H$ means that $G$ and $H$ are isomorphic.

In 1988, Erd\H{o}s~\cite{erdos-problem} asked for the minimum size of a
connected graph of order $n\ge3$ in which every edge lies in a triangle.
The minimum is $\lfloor(3n-2)/2\rfloor$, as Callan showed in his
1990 solution~\cite{3}.
For a connected graph $G$ of order $n$ in which every edge lies on an
$s$-cycle, Corollary~14 of Catlin, Grossman, Hobbs and Lai~\cite[p.~296]{2},
applied to the cycle matroid of $G$, gives
$$
e(G)\ge\ceil{\frac{s(n-1)}{s-1}}
      =n-1+\ceil{\frac{n-1}{s-1}}.
$$
The construction in Section~\ref{sec:edge-size-low} attains this bound
for every $3\le s\le n$. In 2025, Li, Liu and Zhan~\cite{4}
determined the minimum size of a $2$-connected ($3$-connected) graph of order $n$ in which every edge lies in a triangle, and determined the extremal graphs.

In this paper we extend the above results as follows. For $k$-connected graphs of order $n$, we determine the minimum size and maximum diameter
under two separate requirements. The first requires every edge to lie on a cycle of prescribed length,
and the second requires every vertex to do so. For each of the four extremal problems, we identify the parameter triples
for which the extremal graph is unique.

Throughout Sections~\ref{sec:edge-size}--\ref{sec:compare-diameters},
the parameters are integers with $1\le k\le n-1$ and $3\le s\le n$.
The edge condition requires every edge to lie on an $s$-cycle,
and the vertex condition requires every vertex to lie on an $s$-cycle.
The complete graph $K_n$ satisfies both conditions. The edge condition implies the vertex
condition because each vertex of a connected graph of order at least
two is incident with an edge. Let $f(k,n,s)$ and $g(k,n,s)$ denote
the minimum size under the edge and vertex conditions, respectively.
Let $d(k,n,s)$ and $\dv(k,n,s)$ denote the corresponding maximum
diameters. Thus $g(k,n,s)\le f(k,n,s)$ and $\dv(k,n,s)\ge d(k,n,s)$.

We denote by $V(G)$, $E(G)$, $\delta(G)$, $\Delta(G)$ and $\diam(G)$ the vertex set, edge set, 
minimum degree, maximum degree and diameter of a graph $G,$ respectively.
For vertices $x,y$ of a connected graph $G$, we denote their distance by $\dist_G(x,y)$. The cycle of order $n$ is denoted by
$C_n.$ A \emph{diamond} is $K_4$ with one edge deleted. We denote by $\kappa(G)$ the connectivity of a graph $G$.
For an edge $xy\in E(G)$, let $G/xy$ denote the simple graph
obtained by contracting $xy$: identify $x$ and $y$ as a single
vertex, delete the resulting loop, and replace any parallel edges
by a single edge. We write $\overline H$ for the complement of a graph $H$.
For sets $A,B$, let $A\mathbin{\triangle}B=(A\setminus B)\cup(B\setminus A)$ denote their symmetric difference.

For $v\in V(G)$, let $N_G(v)$ denote the neighborhood of $v$ in $G$.
For $S\subseteq V(G)$, we denote by $G[S]$ the subgraph of $G$ induced by $S$.
A vertex $v$ of $G$ is a \emph{cut vertex} if $G-v$ has more components than $G$.
A \emph{block} of $G$ is a maximal connected subgraph of $G$ having no cut vertex of its own.
The blocks of order at least three are precisely the maximal $2$-connected subgraphs. Each cut edge, together with its endpoints,
forms a block of order two.

\section{Minimum size under the edge condition}\label{sec:edge-size}

\begin{theorem}\label{thm:edge-minimum}
Let $k, n, s$ be integers with $1\le k\le n-1$ and $3\le s\le n$, and let $f(k,n,s)$ denote the minimum size of a $k$-connected graph
of order $n$ in which every edge lies on an $s$-cycle. Then
$$
f(k,n,s)=
\begin{cases}
n-1+\ceil{\dfrac{n-1}{s-1}},&k=1,\\[6pt]
n-1+\min\!\left\{\ceil{\dfrac{n-2}{s-2}},\,
1+\ceil{\dfrac{n}{s-1}}\right\},&k=2,\\[6pt]
2n-2,&k=3,\ s=3,\\[3pt]
(3n+3)/2,&k=3,\ s=4,\ n\ge9\text{ odd},\\[6pt]
\ceil{kn/2},&\text{otherwise}.
\end{cases}
$$
\end{theorem}

\begin{theorem}\label{thm:edge-unique}
Let $k, n, s$ and $f(k,n,s)$ be defined as in Theorem 1. Then there is a unique graph attaining $f(k,n,s)$ exactly in the cases listed below.
$$
\boxed{\begin{array}{c|l}
\text{Connectivity}&\text{Necessary and sufficient condition}\\ \hline
k=1 & n\le 2s-1\\[2pt]
k=2 & n\le 2s-2,\ \text{or }s=3\text{ and }n\ge8\text{ is even}\\[2pt]
k=3 & s=3,\ \text{or }(n,s)\in
\{(4,4),(5,4),(5,5),(6,5),(7,4)\}\\[2pt]
k=4 & n\le7,\ \text{or }s=3\text{ and }3\nmid n\\[2pt]
k\ge5 & n=k+1\text{ or }n=k+2.
\end{array}}
$$
\end{theorem}

\begin{figure}[h]
\centering
\includegraphics[width=0.50\textwidth]{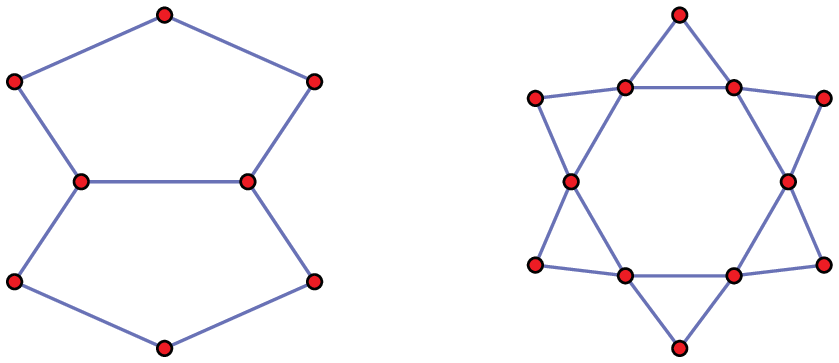}
\caption{The graphs $G(2,8,5)$ (left) and $G(2,12,3)$ (right)}
\label{fig:edge-extremal-examples}
\end{figure}

\Needspace{15\baselineskip}
Let $G(k,n,s)$ be the unique extremal graph in Theorem 2. The graphs $G(2,8,5)$ and $G(2,12,3)$ are depicted in Figure~\ref{fig:edge-extremal-examples}.

In this section an admissible graph satisfies the edge condition, and an
extremal graph attains $f(k,n,s)$. Section~\ref{sec:proof-size}
proves the size formula by giving a lower bound and an attaining
construction in each range. Section~\ref{sec:proof-unique} then
uses that formula to classify equality or construct a second
extremal graph.

\subsection{Cycle powers and matching extensions}

A graph is \emph{edge-pancyclic} if every edge lies on a cycle
of each length from three to the order of the graph.
When the vertices of $C_n$ are labelled $0,1,\ldots,n-1$ in cyclic
order, their labels are read modulo $n$. When a construction uses $m$
cyclically indexed columns, the column subscripts are read modulo $m$.

For a graph $G$ and a positive integer $r$, the \emph{$r$-th power}
of $G$, denoted by $G^r$, is the graph with vertex set $V(G)$ in
which two distinct vertices are adjacent if and only if they are
at distance at most $r$ in $G$. Equivalently,
$$
E(G^r)=\{uv:u,v\in V(G),\ u\ne v,\ \dist_G(u,v)\le r\},
$$
where the distance between vertices in different components is
understood to be infinite.

\begin{lemma}\label{lem:cycle-power}
Let $r$ and $n$ be integers with $r\ge2$ and $n\ge2r+1$.
Then $C_n^r$ is $2r$-regular and $2r$-connected. Moreover, for
any two distinct vertices $u,v\in V(C_n)$, writing
$d=\dist_{C_n}(u,v)$, the graph $C_n^r$ contains a $(u,v)$-path
of length $\ell$ for every integer $\ell$ with
$\ceil{d/r}\le\ell\le n-1$. In particular, $C_n^r$ is edge-pancyclic.
\end{lemma}

{\bf Proof.}
Let $C=C_n$ and $G=C^r$. First, every vertex $v$ of $G$ has precisely $2r$ neighbors; i.e.
$G$ is $2r$-regular. Consequently, $\kappa(G)\le 2r.$

If $n=2r+1$, every two vertices of $C$ are at distance at most $r$, so $G=K_n$ and
$\kappa(G)=n-1=2r$. Next assume $n\ge2r+2$.
To prove the reverse inequality  $\kappa(G)\ge 2r$, let $S\subseteq V(G)$ with
$|S|\le 2r-1$. Choose a direction of traversal of $C$, and list
the vertices of $G-S$ in the resulting cyclic order as
$v_1,\ldots,v_m$, where $m=n-|S|\ge 3$, and let $v_{m+1}=v_1$.
For each $i\in\{1,\ldots,m\}$, let $P_i$ be the
$(v_i,v_{i+1})$-subpath of $C$ obtained by following the chosen
direction from $v_i$ to $v_{i+1}$, and let
$a_i=|V(P_i)\setminus\{v_i,v_{i+1}\}|$.
By the choice of the cyclic order, every internal vertex of $P_i$
belongs to $S$. Moreover, the sets of internal vertices of
$P_1,\ldots,P_m$ are pairwise disjoint and have union $S$. Thus
$$
\sum_{i=1}^m a_i=|S|\le2r-1.
$$
If $a_i\le r-1$, the subpath $P_i$ has length $a_i+1\le r$,
so $v_iv_{i+1}\in E(G-S)$. There is at most one index $i$
with $a_i\ge r$, because two such indices would give
$|S|\ge2r$.

If there is no such index, $v_iv_{i+1}\in E(G-S)$ for every
$1\le i\le m$, so $G-S$ is connected. Otherwise, cyclically relabel
the vertices $v_1,\ldots,v_m$ so that the sole index with $a_i\ge r$
is $i=m$. Then $v_iv_{i+1}\in E(G-S)$ for every
$1\le i\le m-1$. Hence $v_1v_2\cdots v_m$ is a spanning path
of $G-S$, which is again connected.

Therefore deleting fewer than $2r$ vertices cannot disconnect $G$.
This proves $\kappa(G)\ge2r $, and the two inequalities yield
$\kappa(C^r)=2r$.

Let $u,v$ be distinct vertices of $C$, and let
$d=\dist_C(u,v)$. Choose a shortest $(u,v)$-path in $C$.
By choosing the initial vertex and the direction of the cyclic
labeling of $C$, we may assume that this path is
$$
v_0v_1\cdots v_d,
\qquad u=v_0,\quad v=v_d,
\qquad 1\le d\le\lfloor n/2\rfloor.
$$
We construct a $(v_0,v_d)$-path in $G$ of every required length.

First, let $\ceil{d/r}\le\ell\le d$. By division with remainder,
write
$$
d=q\ell+p,\qquad 0\le p<\ell.
$$
Since $\ell\le d\le r\ell$, we have $1\le q\le r$.
If $p>0$, then $q\le r-1$.
Define integers
$$
b_j=jq+\min\{j,p\}\qquad(0\le j\le\ell).
$$
Then $b_0=0$, $b_\ell=d$, and
$$
b_j-b_{j-1}=
\begin{cases}
q+1,&1\le j\le p,\\
q,&p<j\le\ell.
\end{cases}
$$
In particular, $0=b_0<b_1<\cdots<b_\ell=d$, and each difference
$b_j-b_{j-1}$ is at most $r$.
The $(v_{b_{j-1}},v_{b_j})$-subpath of
$v_0v_1\cdots v_d$ has length $b_j-b_{j-1}\le r$.
Consequently, $v_{b_{j-1}}v_{b_j}\in E(G)$ for $1\le j\le\ell$.
Thus
$$
v_{b_0}v_{b_1}\cdots v_{b_\ell}
$$
is a $(v_0,v_d)$-path of length $\ell$ in $G$.

Next, we construct a $(v_0,v_d)$-path $P_t$ of length $t$ for
each integer $t$ with $d\le t\le n-1$.
We do so inductively, maintaining the properties
$$
V(P_t)=\{v_0,\ldots,v_t\}
\qquad\text{and}\qquad
v_{t-1}v_t\in E(P_t).
$$
For $t=d$, let $P_d=v_0v_1\cdots v_d$.
Suppose that $d\le t\le n-2$ and $P_t$ has been constructed.
The vertex $v_{t+1}$ does not belong to $V(P_t)$.
Furthermore,
$$
\dist_C(v_{t-1},v_{t+1})\le2\le r,
\qquad
\dist_C(v_t,v_{t+1})=1.
$$
Hence both $v_{t-1}v_{t+1}$ and $v_tv_{t+1}$ are edges of $G$.
Replace the edge $v_{t-1}v_t$ of $P_t$ by the path
$v_{t-1}v_{t+1}v_t$ to obtain $P_{t+1}$.
Because its internal vertex $v_{t+1}$ is not on $P_t$, this
replacement gives a $(v_0,v_d)$-path of length $t+1$.
It has vertex set $\{v_0,\ldots,v_{t+1}\}$ and contains the edge
$v_tv_{t+1}$, as required for the next induction step.
This proves the assertion for every $d\le t\le n-1$.
Together, the two constructions give all the stated path lengths.

Let $xy\in E(G)$ and let $s$ be an integer with $3\le s\le n$.
Since $1\le\dist_C(x,y)\le r$, the path-length assertion gives
an $(x,y)$-path $P$ of length $s-1$ in $G$.
As $s-1\ge2$, the path $P$ does not contain the edge $xy$.
Therefore $P+xy$ is a cycle of length $s$ containing $xy$.
Thus $G$ is edge-pancyclic. \hfill$\Box$

\begin{lemma}\label{lem:matching-extension}
Let $H$ be a $k$-connected graph, and let $M$ be a matching of $q$ edges in $H$
such that $2q\ge k$ and $H-M$ is $(k-1)$-connected.
Replace the edges of $M$ by edges joining all their endpoints to one new
vertex $w$. The resulting graph is $k$-connected, preserves the
degrees of all vertices in $H$, and has $q$ more edges than $H$.
\end{lemma}

{\bf Proof.} The two assertions about degrees and size changes are obvious.
It suffices to prove the assertion about connectivity.

Let $w$ be the new vertex, let $M=\{x_i y_i:1\le i\le q\}$,
let $G$ be the graph defined by
$$
V(G)=V(H)\cup\{w\},\quad E(G)=\bigl(E(H)\setminus M\bigr)\cup\{wx_i,wy_i:1\le i\le q\}
$$
and let $U=\bigcup_{i=1}^{q}\{x_i,y_i\}$
be the set of endpoints of the edges in $M$. Since $M$ is a matching,
the vertices $x_1,y_1,\ldots,x_q,y_q$ are pairwise distinct. Consequently,
$$
|U|=2q,\qquad N_G(w)=U,\qquad d_G(w)=2q\ge k.
$$

Since $H$ is $k$-connected, $|H|\ge k+1$, and hence $|G|\ge k+2$. To prove that $G$ is $k$-connected, it therefore suffices to show
that $G-S$ is connected for every set $S\subseteq V(G)$ with $|S|\le k-1$.
Fix such a set $S$. We distinguish two cases according to whether $w\in S$.

{\it Case 1. $w\in S$.}

Let $T=S\setminus\{w\}$. Then $T\subseteq V(H)$ and
$$
|T|=|S|-1\le k-2.
$$
Deleting $w$ from $G$ removes all the newly added edges and leaves precisely
the graph $H-M$. Thus
$$
G-S=(H-M)-T.
$$
Since $H-M$ is $(k-1)$-connected and $|T|\le k-2$, the graph $(H-M)-T$ is
connected. Therefore $G-S$ is connected.

{\it Case 2. $w\notin S$.}

In this case $S\subseteq V(H)$. The $k$-connectivity of $H$ and the inequality
$|S|<k$ imply that $H-S$ is connected. Let $a,b$ be any two distinct
vertices of $V(H)\setminus S$, and choose an $(a,b)$-path
$$
P=v_0v_1\cdots v_t
$$
in $H-S$, where $v_0=a$ and $v_t=b$. For each $j\in\{1,\ldots,t\}$,
consider the edge $v_{j-1}v_j$ of $P$.
If $v_{j-1}v_j\notin M$, this edge belongs to $G-S$.
If $v_{j-1}v_j\in M$, both of its endpoints belong to $U\setminus S$,
and the definition of $G$ gives the two edges
$$
v_{j-1}w,\quad wv_j\in E(G-S).
$$
Replace each edge of $P$ that belongs to $M$ by the corresponding
two-edge path $v_{j-1}wv_j$, and retain every other edge of $P$.
Concatenating these edges and two-edge paths in their order along $P$
produces an $(a,b)$-walk in $G-S$. Although this walk may visit $w$
more than once, every walk joining two distinct vertices contains a path
with the same endpoints. Hence $G-S$ contains an $(a,b)$-path.

Since $a$ and $b$ were arbitrary, all vertices of $V(H)\setminus S$
belong to a single component $K$ of $G-S$. Furthermore,
$$
|U\setminus S|\ge |U|-|S|
\ge 2q-(k-1)\ge 1.
$$
Choose $u\in U\setminus S$. Then $u\in V(K)$ and $wu\in E(G-S)$,
so $w$ also belongs to $K$. As
$$
V(G-S)=\bigl(V(H)\setminus S\bigr)\cup\{w\},
$$
the component $K$ contains every vertex of $G-S$. Thus $G-S$ is connected.
\hfill$\Box$

\begin{lemma}\label{lem:matching-on-power}
Let $r$, $n$ and $\ell$ be integers with $r\ge2$ and $n\ge2r+2$.
Let $C$ be the $n$-cycle with vertex set $\{0,1,\ldots,n-1\}$
and cyclic order $0,1,\ldots,n-1,0$. All vertex labels in the
following constructions are read modulo $n$.
\newline\noindent (1) Let $m=\lfloor n/2\rfloor$, and define
$$
M_1=
\begin{cases}
\{i(i+m):0\le i\le m-1\},&n=2m,\\
\{i(i+m):0\le i\le m\},&n=2m+1.
\end{cases}
$$
Then $H_1=C^r+M_1$ is $(2r+1)$-connected and has
$\ceil{(2r+1)n/2}$ edges. Every edge of $H_1$ lies on an
$s$-cycle for every integer $s$ with $1+\ceil{m/r}\le s\le n$.
\newline\noindent (2) Suppose that $\ell\ge r+2$ is odd and $n\ge2\ell$ is even.
Let
$$
M_2=\{i(i+\ell):0\le i\le n-1,\ i\text{ is even}\}.
$$
Then $H_2=C^r+M_2$ is $(2r+1)$-regular and $(2r+1)$-connected.
Every edge of $H_2$ lies on an $s$-cycle for every integer $s$
with $1+\ceil{\ell/r}\le s\le n$.
\end{lemma}

{\bf Proof.}
In (1), each edge of $M_1$ has cyclic distance $m\ge r+1$, so no
edge of $M_1$ belongs to $C^r$. If $n=2m$, $M_1$ is a perfect
matching. If $n=2m+1$, every vertex is incident with one edge of
$M_1$, except vertex $m$, which is incident with two.
In (2), the map $i\mapsto i+\ell$ modulo $n$ is a bijection from
the even-labelled vertices to the odd-labelled vertices, since $n$
is even and $\ell$ is odd. Thus $M_2$ is a perfect matching.
Each edge of $M_2$ has cyclic distance $\ell>r$, so it too is an
added edge. In particular, every vertex has at least one added
neighbor in either construction.

We prove the connectivity assertions simultaneously. Let $H$ be either
$H_1$ or $H_2$, and let $S\subseteq V(C)$ with $|S|\le2r$.
If $|S|<2r$, Lemma~\ref{lem:cycle-power} shows that $C^r-S$, and
hence $H-S$, is connected. Suppose that $|S|=2r$. We may assume
that $C^r-S$ is disconnected, as otherwise there is nothing to prove.

List the surviving vertices in cyclic order on $C$. If two consecutive
surviving vertices have fewer than $r$ deleted vertices between them
in this order, their distance along that subpath of $C$ is at most $r$,
so they are adjacent in $C^r-S$. Consequently, disconnection requires
at least two gaps, each consisting of at least $r$ consecutive deleted
vertices. As $|S|=2r$, there are exactly two such gaps, each has exactly
$r$ vertices, and there are no other deleted vertices.
Thus the surviving vertices form two nonempty intervals of $C$.

Retain the direction of the original cyclic order and rotate the
coordinates so that the shorter surviving interval has relative
coordinates
$$
A=\{0,\ldots,a-1\},
$$
and the other has relative coordinates
$$
B=\{a+r,\ldots,n-r-1\}.
$$
Here $a=|A|\ge1$ and
$$
a\le\left\lfloor\frac{n-2r}{2}\right\rfloor
=\lfloor n/2\rfloor-r.
$$
Both $C^r[A]$ and $C^r[B]$ are connected. It therefore suffices
to find an added edge with one endpoint in each interval.
The relative coordinates need not have the same parity as the original
vertex labels used to define $M_2$.

For $H_1$, take any $h\in A$ and recall that $m=\lfloor n/2\rfloor$.
A vertex at cyclic distance $m$ from the vertex with relative coordinate
$h$ has relative coordinate $h+m$ or $h+n-m$ modulo $n$. These
coordinates agree when $n$ is even. Since $0\le h\le a-1$ and $a+r\le m$,
$$
a+r\le h+m\le h+n-m\le a-1+n-m\le n-r-1.
$$
Thus every edge of cyclic distance $m$ with one endpoint in $A$
has its other endpoint in $B$. Each vertex of $A$ is incident with
such an edge of $M_1$, so $M_1$ joins $A$ to $B$.

For $H_2$, first suppose that $a=1$. The unique vertex of $A$ has
exactly one neighbor joined to it by an edge of the perfect matching
$M_2$. This neighbor has relative coordinate $\ell$ or $n-\ell$,
according to whether the original label of the vertex in $A$ is even
or odd. Both coordinates belong to $B$, since
$$
r+1\le\ell\le n-\ell\le n-r-1.
$$
Now suppose that $a\ge2$. The vertices at relative coordinates $0$
and $1$ have consecutive original labels, so one of them has an odd
original label. Let $h\in\{0,1\}$ be its relative coordinate.
Its neighbor joined to it by an edge of $M_2$ is the vertex whose
original label is smaller by $\ell$ modulo $n$. Therefore this neighbor
has relative coordinate $n-\ell+h$. Moreover,
$$
a+r\le n/2\le n-\ell\le n-\ell+h
\le n-\ell+1\le n-r-1,
$$
where we have used $n\ge2\ell$ and $\ell\ge r+2$.
Thus this neighbor belongs to $B$, and an edge of $M_2$ joins
$A$ to $B$. In all cases $H-S$ is connected. Since $H$ has at
least $2r+2$ vertices, it is $(2r+1)$-connected.

The graph $C^r$ is $2r$-regular and has $rn$ edges by
Lemma~\ref{lem:cycle-power}. In (1), $|M_1|=\ceil{n/2}$, so
$$
e(H_1)=rn+\ceil{n/2}=\ceil{(2r+1)n/2}.
$$
In (2), adding the perfect matching $M_2$ increases every degree by
one, so $H_2$ is $(2r+1)$-regular.

Finally, let $xy$ be an added edge, and let $d=\dist_C(x,y)$.
Then $d=m$ in (1), and $d=\ell$ in (2). For any integer $s$ with
$1+\ceil{d/r}\le s\le n$, Lemma~\ref{lem:cycle-power} gives an
$(x,y)$-path $P$ of length $s-1$ in $C^r$. Since $xy\notin E(C^r)$,
the graph $P+xy$ is an $s$-cycle containing $xy$.
Every edge of $C^r$ lies on an $s$-cycle for each $3\le s\le n$
by the same lemma. As the stated lower bounds on $s$ are at least
three, this proves both cycle assertions. \hfill$\Box$

\subsection{Proof of the minimum-size theorem}\label{sec:proof-size}

Let $G$ be any admissible $k$-connected graph of order $n$.
Since $\delta(G)\ge k$, the degree sum gives
$$
e(G)\ge\ceil{kn/2}.
$$
We sharpen this bound where needed and exhibit a graph attaining
the stated minimum in each case.

\subsubsection{Connectivity $1$ and $2$}\label{sec:edge-size-low}

\begin{lemma}\label{lem:short-cover}
Let $G$ be a connected graph of order $n$, let $r=e(G)-n+1$,
and let $\mathcal C$ be a family of $p$ $s$-cycles such that
each member has an edge belonging to no other member. Then
$p\le r$. If $\mathcal C$ covers every edge of $G$, then $e(G)\le sp$.
If $G$ is $2$-connected and $p=r$, then $n\le(s-2)r+2$.
\end{lemma}

{\bf Proof.}
Write $\mathcal C=\{C_1,\ldots,C_p\}$. For each
$i\in\{1,\ldots,p\}$, choose an edge $e_i\in E(C_i)$ that
belongs to no other member of $\mathcal C$. Thus the edges
$e_1,\ldots,e_p$ are distinct, and $e_j\notin E(C_i)$ whenever
$j\ne i$. Let $G_0=G$ and, for $1\le i\le p$, let
$$
G_i=G-\{e_1,\ldots,e_i\}.
$$
We show inductively that every $G_i$ is connected. The graph
$G_0$ is connected by hypothesis. Suppose that $G_{i-1}$ is
connected. None of $e_1,\ldots,e_{i-1}$ belongs to $C_i$, so
$C_i$ is still a subgraph of $G_{i-1}$. If $e_i=x_iy_i$, then
$C_i-e_i$ is an $(x_i,y_i)$-path in $G_i$. Hence $e_i$ is not
a cut edge of $G_{i-1}$, and deleting it leaves $G_i$ connected.
This completes the induction.

In particular, $G_p$ is a connected spanning subgraph of $G$
with exactly $e(G)-p$ edges. Every connected graph of order $n$
has at least $n-1$ edges, so
$$
e(G)-p\ge n-1.
$$
Consequently, $p\le e(G)-n+1=r$.
If the family covers every edge, counting edges with multiplicity
gives $e(G)\le sp$.

Now suppose that $G$ is $2$-connected, and fix an arbitrary
vertex $v\in V(G)$. Let
$$
c_v=|\{i\in\{1,\ldots,p\}:v\in V(C_i)\}|,
\qquad
I_v=\{i\in\{1,\ldots,p\}:v\notin V(C_i)\}.
$$
Thus $c_v$ is the number of cycles in $\mathcal C$ containing
$v$, and $I_v$ indexes the remaining $p-c_v$ cycles. Since $G$
is $2$-connected, $G-v$ is connected. For each $i\in I_v$, the
entire cycle $C_i$, including the previously chosen edge $e_i$,
is a subgraph of $G-v$. Starting from $G-v$, delete precisely
the edges $e_i$ with $i\in I_v$, one at a time, and denote the
resulting graph by
$$
H_v=(G-v)-\{e_i:i\in I_v\}.
$$
At the step when $e_i$ is deleted, every edge of $C_i$ is still
present, because no edge $e_j$ with $j\ne i$ belongs to $C_i$.
Deleting $e_i$ therefore leaves the path $C_i-e_i$ joining its
endpoints and preserves connectivity. It follows inductively
that $H_v$ is connected. This also holds when $I_v$ is empty,
in which case $H_v=G-v$.

The graph $H_v$ has $n-1$ vertices. Deleting $v$ removes exactly
$\deg(v)$ edges, and the subsequent deletions remove a further
$p-c_v$ distinct edges. Hence
$e(H_v)=e(G)-\deg(v)-(p-c_v)$. Since a connected graph of order
$n-1$ has at least $n-2$ edges, we obtain
$$
e(G)-\deg(v)-(p-c_v)\ge n-2.
$$
When $p=r$, this gives $c_v\ge\deg(v)-1$. Summing over the
vertices gives $sr\ge2e(G)-n=n+2r-2$.
\hfill$\Box$

An inclusion-minimal cover of the edges by $s$-cycles satisfies
the hypothesis of Lemma~\ref{lem:short-cover}, because every
selected cycle has an edge covered by no other selected cycle.

{\bf Connectivity $1$.}
Choose an inclusion-minimal cover of the edges of $G$ by $s$-cycles.
Lemma~\ref{lem:short-cover} gives
$n-1=e(G)-r\le(s-1)r$. Since $r$ is an integer, this implies
$$
e(G)\ge n-1+\ceil{\frac{n-1}{s-1}}.
$$
Set
$q=\ceil{(n-1)/(s-1)}$ and $d=q(s-1)+1-n$.
If $q=1$, use $C_s$. Otherwise take two $s$-cycles sharing a path of
length $d$ and attach $q-2$ more $s$-cycles at a common vertex of
attachment in their union, using new vertices elsewhere. When $d=0$,
the first two cycles share one vertex. Since $0\le d\le s-2$, this
gives order $q(s-1)+1-d=n$ and size $qs-d=n+q-1$.

{\bf Connectivity $2$.}
Choose an inclusion-minimal cover $\mathcal C$ of the edges of $G$
by $p$ $s$-cycles, and let $r=e(G)-n+1$.
Let $q_1=\ceil{(n-2)/(s-2)}$ and $q_2=1+\ceil{n/(s-1)}$.
If $p=r$, the lemma gives $r\ge q_1$. If $p<r$, then
$n+r-1=e(G)\le s(r-1)$ gives $r\ge q_2$. Hence
$e(G)\ge n-1+\min\{q_1,q_2\}$. The cycle $C_s$ attains this bound
when $n=s$.

Suppose $n>s$ and $q=q_1\le q_2$. Set $L=q(s-2)+3-n$ and $b=s-L$,
so that $1\le L\le s-2$ and $b\ge2$. Take three internally disjoint
$(u,v)$-paths $P,Q_1,Q_2$ of lengths $L,b,b$, respectively.
Add $q-2$ internally disjoint $(u,z)$-paths of length $s-1$,
where $uz$ is the edge of $P$ incident with $u$.
This preserves $2$-connectivity and gives order
$q(s-2)+3-L=n$ and size $n+q-1$. Every edge lies on an $s$-cycle
formed by $P$ and one of $Q_1,Q_2$, or by $uz$ and an added path.

If $q_2<q_1$, set $p=q_2-1$ and $d=p(s-1)-n$. Then
$0\le d\le s-2$ and $p(s-1)\ge n>(p+1)(s-2)+2$, so $p>s$.
Start with two $s$-cycles sharing a path of length $d$, and join a
private vertex of each by a chain of $p-2$ further $s$-cycles.
Consecutive cycles in the chain meet in one vertex, with distinct
entry and exit vertices in each cycle and no further intersections.
The resulting order is $p(s-1)-d=n$ and the size is $ps-d=n+p$.
When $d=0$, the $p$ cycles form a ring and deleting any one vertex
breaks at most one intersection. When $d>0$, the first two cycles
form a $2$-connected union. After any one deletion, each remaining
part of the chain still attaches to this union. Thus this construction
also gives a $2$-connected graph of the required size.

\subsubsection{Connectivity $3$}\label{sec:size-three}

\paragraph{Triangles and $4$-cycles}

\begin{lemma}\label{lem:triangles}
A $3$-connected graph of order $n$ whose every edge lies in
a triangle has at least $2n-2$ edges, and this bound is attained.
\end{lemma}

{\bf Proof.}
Partition the triangles into classes under the equivalence relation
generated by sharing an edge. The union $B_i$ of the triangles in
class $i$ has order $n_i$ and size at least $2n_i-3$. Indeed, start
with one triangle and add triangles along edges already present.
Each new vertex then brings at least two new edges. If equality
holds, the last new vertex has degree two in $B_i$. The same
conclusion holds if $B_i$ is a triangle.

If there is just one class, the minimum degree of $G$ is at least
three, so $e(G)\ge2n-2$. Otherwise each $B_i$ meets the other
unions in at least three vertices, since an intersection of size
at most two would separate a private vertex of $B_i$ from the rest.
Let $b$ be the number of classes and let $d_v$ count the unions
containing $v$. Since the unions partition the edges,
$$
e(G)\ge 2\sum_i n_i-3b
=2n+2\sum_{d_v\ge2}(d_v-1)-3b
\ge 2n+\sum_{d_v\ge2}d_v-3b
\ge 2n.
$$
The wheel formed by joining one vertex to all vertices of $C_{n-1}$
is $3$-connected. Its $2n-2$ edges are covered by the triangles
through the central vertex.
\hfill$\Box$

\begin{lemma}\label{lem:odd-four-lower}
Let $G$ be a $3$-connected graph of odd order $n\ge9$ in which
every edge lies in a $4$-cycle. Then $e(G)\ge(3n+3)/2$.
\end{lemma}

{\bf Proof.}
If the bound fails, the degree sum gives one vertex $v$ of degree
four and all other vertices of degree three. Let $A=N(v)$ and
$B=V(G)\setminus(A\cup\{v\})$.

First, $A$ is independent. The number of edges from $A$ to $B$
is $8-2e(G[A])$, and $3$-connectivity forces at least three
such edges. Thus $e(G[A])\le2$. If two edges in $G[A]$ meet at
$a$, the edge $va$ lies in no $4$-cycle. If $G[A]$ has an edge
$ab$ and is a matching, write $N(a)=\{v,b,x\}$ and
$N(b)=\{v,a,y\}$. $4$-cycles through $ab,va,vb$ force
$xy,xc,yd\in E(G)$ for some $c,d\in A\setminus\{a,b\}$.
If $c=d$, deleting $v$ separates $\{a,b,c,x,y\}$ from the
remaining vertices. If $c\ne d$, deleting $c,d$ separates
$\{v,a,b,x,y\}$ from the remaining vertices. Both are
impossible.

On $B$, let $F$ be the loopless multigraph in which each $a\in A$
labels an edge joining its two neighbors in $B$. For $x\in B$,
write $r(x)=\deg_F(x)$ and $N_B(x)=N_G(x)\cap B$, so
$|N_B(x)|=3-r(x)$. $4$-cycles give the following constraints.
\begin{enumerate}
\item For each edge $xz$ of $F$, at least one of $r(x),r(z)$
is at least two, by the $4$-cycle through $va$ when $a$
labels $xz$.
\item If $xz$ has label $a$ and $r(x)=1$, a $4$-cycle through
$ax$ forces $x,z$ to have a common neighbor in $B$. Thus $r(z)=2$.
\item If $r(x)=2$ and $N_B(x)=\{y\}$, a $4$-cycle through
$xy$ forces $y$ to be adjacent in $G[B]$ to an $F$-neighbor
of $x$.
\end{enumerate}

We claim that $\Delta(F)\le2$. If $r(x)=3$, its $F$-neighbors
all have degree at least two by the second constraint. If it has
three distinct neighbors, the fourth edge of $F$ cannot raise
all three degrees to two. If all three edges are parallel, the
fourth edge is isolated as an edge of $F$, contrary to the first
constraint. Otherwise $F$ has two copies of $xy$ and one edge
$xz$ at $x$. The fourth edge must be $zt$ to make $r(z)\ge2$.
If $t=y$, both $F$-neighbors of $z$ have degree three. If
$t\ne y$, the only $F$-neighbor of $y$ has degree three. Either
case violates the third constraint, since vertices of degree
three in $F$ have no neighbors in $G[B]$.

There are no nontrivial path components in $F$. Such a component
would have length two or four, since there are four edges and
no single-edge component. For a two-edge path, the second
constraint forces its three vertices to have a common neighbor
in $B$. For a four-edge path, apply the third constraint to its
middle vertex and the second constraint at its endpoints. At least
one of its initial or terminal triples then has a common
neighbor in $B$. In both cases, orient the path so that
$x_0,x_1,x_2$ are its first vertices and have a common neighbor
$y\in B$. Let $z$ be the other neighbor of $x_0$ in $B$, and
let $a_0$ label $x_0x_1$. A $4$-cycle through $x_0z$ must
continue from $x_0$ through $a_0$ or $y$. Since $z$ has no
edge to $v$ or $x_1$, the only way to close the cycle is via
$zx_2$. This is impossible if the component has length four,
since then $N_B(x_2)=\{y\}$. If it has length two and $a_1$
labels $x_1x_2$, the six vertices $x_0,x_1,x_2,y,a_0,a_1$
have no neighbors outside their set other than $v,z$. Since
$n\ge9$, deletion of $v,z$ disconnects $G$.

Thus the four vertices incident with $F$ have degree two in $F$.
Let $U$ be their set. Each has exactly one neighbor in $G[B]$.
The third constraint implies that each such neighbor $y$ has
at least two neighbors in $U$, so $y\notin U$. Its third
neighbor $w$ also lies in $U$. Otherwise a $4$-cycle through
$yw$ would require $w$ to have a neighbor in $A$, since the
two other neighbors of $y$ have all their remaining neighbors
in $A$. As $y$ ranges over the neighbors in $B$ of vertices of
$U$, the sets $N_B(y)$ partition $U$ into triples, contrary to
$|U|=4$.
\hfill$\Box$

The preceding two lemmas give $e(G)\ge2n-2$ when $s=3$ and
$e(G)\ge(3n+3)/2$ when $s=4$ and $n\ge9$ is odd.
For $s=4$ and either even $n$ or $n\in\{5,7\}$, the degree bound gives
$$
e(G)\ge\ceil{3n/2}.
$$
We now construct graphs attaining these bounds.

For $m\ge3$, write $P_m=C_m\mathbin{\square}K_2$ for the prism and
let $M_{2m}$ be the cycle $0,1,\ldots,2m-1,0$ with its antipodal
matching. View each as a cyclic sequence of $m$ columns, each with
two vertices joined by a rung. The $i$th column of $M_{2m}$ is
$\{i,i+m\}$. Two edges match each column to the next. These edges
preserve the two layers except at the last-to-first link of $M_{2m}$,
where they interchange the layers.

Both graphs are cubic and $3$-connected. If two deletions empty
one column, the remaining columns form an intact ladder. Otherwise
each column stays connected and at most one link loses both its
matching edges, since this requires a deletion in each of its two
columns. The surviving columns are therefore connected.

In $P_m$, the two layer paths on $t$ consecutive columns together
with their endpoint rungs give a cycle of length $2t$. Varying the
interval covers every edge for $2\le t\le m$. In particular, $P_m$
attains the degree bound at length four.

For $n=4$ use $K_4$. For $n=5$ use the wheel on a rim $v_0v_1v_2v_3v_0$,
whose rim and cycles $wv_i v_{i+1}v_{i+2}w$ cover every edge, where
$w$ is the center and the subscripts are read modulo four.

For $n=7$, let $H_7=M_8/04$, with $w$ the merged vertex.
The endpoints of $04$ have no common neighbor. Also, $M_8-\{0,4\}$
contains the spanning cycle $1237651$. Deletions containing $w$
leave that cycle with at most one vertex deleted. All other deletions
use the $3$-connectivity of $M_8$. Thus $H_7$ is simple and
$3$-connected. The following $4$-cycles cover its eleven edges:
$$
w123w,\quad w567w,\quad12651,\quad23762.
$$
We also record its covering pentagons for later use:
$$
w1237w,\quad w3265w,\quad w1567w.
$$

Finally, for odd $n=2m+1\ge9$, add to $P_m$ a vertex $w$ with
the same three neighbors as a chosen vertex $a$. More generally,
this operation preserves $3$-connectivity in a $3$-connected
graph, since the old graph remains connected after at most two
deletions and at least one neighbor of $w$ survives. The old edges
keep their $4$-cycles, and the new edge $wx$ lies in $wxayw$
for another neighbor $y$ of $a$. The resulting graph has $3m+3$
edges and attains the bound in Lemma~\ref{lem:odd-four-lower}.

\paragraph{Cycle lengths at least five}\label{sec:size-three-long}

For $s\ge5$, every admissible graph $G$ satisfies
$$
e(G)\ge\ceil{3n/2}.
$$
It remains to construct graphs attaining this degree bound.
For even order $2m$ we use cubic graphs. For odd order $2m-1$ we
choose a cubic graph $F$ of order $2m$ and contract an edge $xy$
whose endpoints have no common neighbor. In general, contracting $xy$
removes the edge itself and merges one pair of edges for each common
neighbor of $x$ and $y$. Thus
$$
 e(F/xy)=e(F)-1-|N_F(x)\cap N_F(y)|.
$$
For the chosen edge this gives $|F/xy|=2m-1$ and $e(F/xy)=3m-1$.

\paragraph{Two layers.}\label{sec:two-layer-criterion}
Let $m,j$ be integers with $m\ge3$, $1\le j<m$, and $2j\ne m$.
Define $J(m,j)$ to be the graph with vertex set
$$
V(J(m,j))=\{u_0,\ldots,u_{m-1}\}\cup\{v_0,\ldots,v_{m-1}\},
$$
where the $2m$ displayed vertices are distinct, and edge set
$$
\begin{aligned}
E(J(m,j))={}&\{u_i u_{i+1}:0\le i<m\}\\
&{}\cup\{u_i v_i:0\le i<m\}\\
&{}\cup\{v_i v_{i+j}:0\le i<m\}.
\end{aligned}
$$
All subscripts in this definition and the discussion of $J(m,j)$
are read modulo $m$. The restriction $2j\ne m$ ensures that
$v_{i-j}$ and $v_{i+j}$ are distinct, so $J(m,j)$ is a simple
cubic graph of order $2m$.
Call $u_0u_1\cdots u_{m-1}u_0$ the outer cycle, the edges
$u_i v_i$ spokes, and the edges $v_i v_{i+j}$ inner edges. Let $g=\gcd(m,j)$ and $L=m/g$.
The inner cycles are the residue classes modulo $g$ and have length $L\ge3$.

Consider a graph consisting of an outer cycle, an inner $2$-factor
and the spokes $u_i v_i$. Let $S$ be a set of at most two vertices.
If $S$ contains at most one outer vertex, the surviving outer vertices
induce a connected graph. Every surviving inner vertex $v_i$ with
$u_i\notin S$ reaches this graph by its spoke. If $v_i$ survives and
$u_i\in S$, at least one of its two inner neighbors survives. The
spoke at that neighbor joins it to a surviving outer vertex.

If $S$ consists of two outer vertices, the entire inner $2$-factor
survives. Suppose that one surviving outer path contains, for each inner
component, a vertex whose spoke joins it to that component. Then all
inner components are connected through this path, and every other
surviving outer vertex is joined to an inner component by its spoke.
In $J(m,j)$, a longest surviving outer path contains at least
$\ceil{(m-2)/2}\ge g$ consecutive indices, since $m\ge3g$. It therefore
contains an index from every inner residue class.

\begin{lemma}\label{lem:ec3-contractions}
The graph $J(m,j)$ is $3$-connected. Each of the following contractions
preserves simplicity and $3$-connectivity.
\begin{enumerate}
\item An inner edge in any $3$-connected graph consisting of an
outer cycle, an inner $2$-factor, and the spokes $u_i v_i$, provided
its inner component has length at least four.
\item A spoke of $J(m,j)$.
\item An outer edge of $J(m,2)$ when $m\ge6$ is even.
\end{enumerate}
\end{lemma}

{\bf Proof.}
The preceding criterion gives $3$-connectivity of $J(m,j)$.
For each contraction, the endpoints of the edge have no common
neighbor, so the contraction is simple. A cut of size at most
two in the contracted graph must contain the merged vertex.
We therefore delete the two endpoints of the edge and at most one
more vertex in the original graph.

If the contracted edge is inner, the surviving outer cycle or
path is connected. When an outer vertex $u_h$ is deleted, only
$v_h$ can lose its spoke, and its two inner neighbors cannot
both be the endpoints of the contracted edge, since that edge is
in a component of length at least four.

For the spoke $u_0v_0$, only a further outer deletion needs
attention. A longer outer path contains $g$ consecutive
indices, so it meets every inner component, including the
path obtained by removing $v_0$.

For the outer edge $u_0u_1$ of $J(m,2)$, after a further inner
deletion each inner parity cycle remains connected and has
a spoke to the surviving outer path. After a further outer
deletion the two parity cycles are intact and are joined by
the spokes at the endpoints of a surviving edge of the outer path
on $2,\ldots,m-1$.
\hfill$\Box$

The cycles
$$
D_i=v_i u_i u_{i+1}\cdots u_{i+j}v_{i+j}v_i
\qquad\text{(D)}
$$
have length $j+3$. Each outer edge belongs to $j$ of these
cycles, each spoke to two, with starts differing by $j$, and
each inner edge to one.

For $2\le j\le m-2$ with $2j\ne m$, let $L=m/\gcd(m,j)$
and define
$$
J^-(m,j)=
\begin{cases}
J(m,j)/v_0v_j,&L\ge4,\\
J(m,j)/u_0v_0,&L=3.
\end{cases}
$$
Thus $J^-(m,j)$ is obtained by contracting the inner edge $v_0v_j$
when $L\ge4$, and the spoke $u_0v_0$ when $L=3$.
Every edge of $J^-(m,j)$ still lies in a $(j+3)$-cycle.
In the first case only $D_0$ is lost, so all remaining edges
retain a designated cycle. In the second case only
$D_0,D_{-j}$ are lost. Outer edges retain a cycle because
$j\ge3$, except when $j=2,m=6$, when the two discarded outer
paths are edge-disjoint. A surviving spoke cannot lose both
of its starts. The two inner edges $v_0v_j,v_0v_{-j}$ are
covered using, before contraction, the inner paths
$v_0v_jv_{-j}$ and $v_0v_{-j}v_j$, their endpoint spokes,
and the backward and forward outer paths of length $j$ from
$u_0$. Each cycle has length $j+4$ and contains $u_0v_0$.
Lemma~\ref{lem:ec3-contractions} proves the required connectivity.

We also use $J(2j,2)$ for $j\ge3$ at length $j+3$. Its covering
cycles consist of a forward outer path of length two, its two
endpoint spokes, and the complementary path of length $j-1$
in the corresponding inner parity cycle. Each outer edge and
spoke belongs to two such cycles, and each inner edge belongs to
$j-1$. Let $J(2j,2)/u_0u_1$ denote the graph obtained from
$J(2j,2)$ by contracting the outer edge $u_0u_1$.
Under this contraction, only the cycles starting at $-1,0$
are lost. Every other outer edge retains a cycle, every spoke
retains a start of its parity, and every inner edge loses at most
one cycle. Thus every edge of $J(2j,2)/u_0u_1$ lies on a
$(j+3)$-cycle.

\paragraph{Winding cycles.}
Choose $q$ columns. Starting at either vertex of the first column,
visit the columns once in cyclic order, using the rung in each
chosen column and one matching edge to reach the next column.
This gives a simple cycle of length $m+q$ exactly when $q$ is even
in $P_m$ and odd in $M_{2m}$. Indeed, the walk must return to its
starting layer, and a rung or a matching edge across the layer
interchange changes that layer. The two starting choices cover
both matching edges between each pair of consecutive columns.
Each chosen column contributes its rung to both cycles. We call
these \emph{winding cycles}.

\paragraph{Even order.}
Write $n=2m$. The prism $P_m$ covers every even length by the
construction above. For $n=6$ and $s=5$, a pentagon in the triangular
prism consists of a one-edge path in one layer, the two-edge path
with the same endpoints in the other, and their endpoint spokes.
Symmetry supplies a pentagon through every edge.

For $5\le s\le m$ odd, let $j=s-3$. Use $J(m,j)$ and its cycles
(D) if $2j\ne m$, and $J(2j,2)$ and the preceding covering cycles
if $2j=m$. For the remaining odd lengths, $m<s\le2m-1$ and $m\ge4$,
use $P_m$ if $m$ is odd and $M_{2m}$ if $m$ is even. The
winding cycles with $q=s-m$ have length $s$. Here
$1\le q\le m-1$ and its parity is as required. Varying the
chosen columns and the starting vertex covers every edge.

\paragraph{Odd order.}
Write $n=2m-1$. For $n=5$, the wheel has covering Hamiltonian
cycles obtained by replacing one rim edge by its two-edge path
through the center. At $n=7$, $H_7$ has the covering pentagons
given above. Its edges are also covered by the $6$-cycles
$w51237w$, $w12673w$ and $1237651$, and by the Hamiltonian
cycles $w512673w$ and $w156237w$.

Let $n\ge9$. For $5\le s\le m+1$, let $j=s-3$.
Use $J^-(m,j)$ if $2j\ne m$, and $J(2j,2)/u_0u_1$ if $2j=m$.
For $s\ge m+2$, use $P_m$ if $m$ is odd and $M_{2m}$ if $m$
is even, and contract the rung in column $0$. The endpoints of that
rung have no common neighbor, and deleting them leaves a ladder
with a spanning cycle. The contraction is therefore simple and
$3$-connected. Deleting the merged vertex and at most one more
vertex leaves a connected subgraph of that ladder, while deletions
avoiding the merged vertex use $3$-connectivity of the parent.

For odd $s$, choose $q=s-m$ rung columns outside column $0$, so a
winding cycle meets just one end of the contracted rung and retains
length $s$. For even $s$, choose $q=s+1-m$ rung columns including
column $0$, so the cycle loses one edge and has length $s$ after
contraction. In both cases $m+q$ is odd, as required in the chosen
parent. We can include any prescribed column other than $0$ among
the rung columns, and the two starting choices cover both matching
edges at every link. Thus every remaining edge is covered.

\subsubsection{Connectivity $4$}\label{sec:size-four}

Every admissible $4$-connected graph $G$ satisfies
$$
e(G)\ge2n.
$$
By Lemma~\ref{lem:cycle-power}, $C_n^2$ is $4$-connected and
edge-pancyclic, and its size $2n$ attains this bound.

\subsubsection{Connectivity $5$ at orders ten and above}\label{sec:size-five}

Every admissible $5$-connected graph $G$ satisfies
$$
e(G)\ge\ceil{5n/2}.
$$
To attain this bound, we need $5$-regular examples at even order, and examples with
one vertex of degree six and all others of degree five at odd order.
These degree sequences give size $\ceil{5n/2}$.

\paragraph{Triangles}\label{sec:size-five-triangles}

For $m\ge5$, let $Y_m$ have vertices $u_i,v_i$ indexed modulo $m$,
with edges
$$
u_i u_{i+1},\qquad v_i v_{i+2},\qquad
u_i v_{i-1},\quad u_i v_i,\quad u_i v_{i+1}.
$$
It is $5$-regular, and its edges lie in the triangles
$$
u_i u_{i+1}v_i u_i,\qquad
u_i u_{i+1}v_{i+1}u_i,\qquad
S_i=u_i v_{i-1}v_{i+1}u_i.
$$
To prove $5$-connectivity, delete $p$ vertices $u_i$ and $q$
vertices $v_i$, where $p+q\le4$. If $p\le1$, the surviving $u_i$
are connected and every surviving $v_i$ has a neighbor among them.
If $q\le1$, the surviving $v_i$ are connected when $m$ is odd,
and form two parity components when $m$ is even. In the latter
case some $u_i,v_i$ both survive since $m>p+q$. At least one of
$v_{i-1},v_{i+1}$ survives and joins the other parity component
to $u_i$. Every surviving $u_i$ has a surviving neighbor $v_j$.
For $p=q=2$, consecutive deletions on the $u_i$-cycle leave
a path to which every surviving $v_i$ attaches. Otherwise
let the deleted vertices be $u_0,u_j$, where $2\le j\le m-2$.
The two surviving paths are joined through $v_0$ or $v_j$
if either survives, and through $v_{-1}v_1$ if both are deleted.
Every surviving $v_i$ has a neighbor on one of these paths.

At odd order $2m+1$, apply Lemma~\ref{lem:matching-extension} to $Y_m$
with the matching
$$
M_0=\{u_{-1}u_0,u_1u_2,v_{-1}v_1\}.
$$
We use the following sufficient condition for deleting a matching of
two outer edges and one inner edge to leave a $4$-connected graph.
The two outer edges must have four distinct common inner neighbors
in total, and each must have a common inner neighbor that is an end
of the inner edge. Indeed, for any set $T$ of at most three vertices,
$Y_m-T$ is $2$-connected. An edge cut there consisting of matching
edges must contain at least two edges. If it contains both outer
edges, their four common neighbors must all belong to $T$.
If it contains one outer edge and the inner edge, their shared
neighbor would have to belong to $T$, even though it is an end
of a surviving edge. This rules out such a cut. For $M_0$, the
two common-neighbor pairs are $\{v_{-1},v_0\}$ and $\{v_1,v_2\}$.

Call the extended graph $Z_0$ and its new vertex $w$. Each remaining
outer edge and each central cross edge $u_i v_i$ retains a displayed
triangle. Each other cross edge and each remaining inner edge is
covered by a surviving $S_i$, except $u_0v_{-1}$ and $u_0v_1$.
The former lies in the triangle $wu_0v_{-1}w$ and the latter in
$u_0u_1v_1u_0$. Every end of $M_0$ has a cross neighbor among
the other endpoints, so all edges at $w$ lie in triangles as well.

\paragraph{Longer cycles}\label{sec:size-five-long}

At even order $n\ge10$, let
$$
E_n=C_n^2+\{i(i+5):i\text{ is even}\}.
$$
Lemma~\ref{lem:matching-on-power}(2) gives $5$-connectivity and
a cycle of each length $4,\ldots,n$ through every edge. The added
edges form a perfect matching.

For odd order $n\ge11$ and $4\le s<n$, apply
Lemma~\ref{lem:matching-extension} to $E_{n-1}$ with the three matching
edges starting at $0,2,4$. After their deletion, the remaining graph
consists of the spanning square $C_{n-1}^2$ and the other $(n-1)/2-3$
matching edges. It is therefore $4$-connected by
Lemma~\ref{lem:cycle-power}.
Call the extended graph $B_n$. Its old edges retain their cycles
of lengths $4,\ldots,n-1$, since those cycles can be chosen using
only base edges and the edge being covered. The new vertex has
neighbor set $X_0=\{0,2,4,5,7,9\}$. Each of its neighbors $x$ has
another neighbor $y$ of the new vertex at cyclic distance at most
four. An $(x,y)$-path of length $s-2$ in the square, given by
Lemma~\ref{lem:cycle-power}, supplies an $s$-cycle through the new edge.

For odd order $n=2m+1\ge11$ and $s=n$, use the graph $A_n$ given
by Lemma~\ref{lem:matching-on-power}(1) with $r=2$, obtained from
$C_n^2$ by adding $i(i+m)$ for $0\le i\le m$.

\subsubsection{The four smallest orders at connectivity at least $5$}

Every admissible graph $G$ in this range satisfies
$$
e(G)\ge\ceil{kn/2}.
$$
The following proposition supplies graphs attaining this bound.

\begin{proposition}\label{prop:dense-size}
If $k\ge5$ and $k+1\le n\le k+4$, there is an edge-pancyclic
$k$-connected graph of order $n$ and size $\ceil{kn/2}$.
\end{proposition}

{\bf Proof.}
For even $k=2r$, use $C_n^r$. For odd $k=2r+1$, use $K_n$ if
$n=k+1$. Otherwise apply Lemma~\ref{lem:matching-on-power}(1)
with $m=\lfloor n/2\rfloor\le r+2\le2r$. This supplies all
cycle lengths from three to $n$ through each edge.
\hfill$\Box$

\subsubsection{Connectivity at least $6$ at larger orders}

Every admissible graph $G$ in this range satisfies
$$
e(G)\ge\ceil{kn/2}.
$$
We construct graphs attaining this bound. Write $P(n,r)=C_n^r$.

\begin{proposition}\label{prop:high-size}
If $k\ge6$ and $n\ge k+5$, there is an edge-pancyclic
$k$-connected graph of order $n$ and size $\ceil{kn/2}$.
\end{proposition}

{\bf Proof.}
For $k=2r$, use $P(n,r)$. Suppose $k=2r+1$, and let
$m=\lfloor n/2\rfloor$. If $m\le2r$, use the edges of cyclic
distance $m$ supplied by Lemma~\ref{lem:matching-on-power}(1).
If $m>2r$, let $L$ be the smallest odd integer greater than $r+1$.
In particular, $L+1\le2r<m$. For even $n$, let
$$
M^{\mathrm{ev}}_{n,r}=\{i(i+L):i\text{ is even}\}.
$$
The graph $P(n,r)+M^{\mathrm{ev}}_{n,r}$ works by
Lemma~\ref{lem:matching-on-power}(2), since
$r+2\le L\le\min\{n/2,2r\}$.

For odd $n=2m+1$, add one edge from each even label $i$ to the odd label
$$
\begin{cases}
i-L,& i\ge L,\\
i-L-1+n,& i<L.
\end{cases}
$$
The odd targets run from $1$ to $n-L-1$ in the first case and
from $n-L-1$ to $n-2$ in the second, in steps of two. Thus each
vertex gains one in degree except $n-L-1$, which gains two. The
added edges have cyclic distances $L,L+1$, both at most $2r$,
so Lemma~\ref{lem:cycle-power} gives every required cycle length.

It remains to check connectivity for this last construction. Suppose
that a set $S$ of at most $2r$ vertices separates the graph. It also
separates its spanning subgraph $C_n^r$, so $|S|=2r$ by
Lemma~\ref{lem:cycle-power}. By the gap argument in the proof of
Lemma~\ref{lem:matching-on-power}, the surviving vertices form two
nonempty intervals in the cyclic order, separated by two gaps of $r$
deleted vertices each. Give the two intervals relative coordinates $[0,a-1]$ and
$[a+r,n-r-1]$, with $a+r\le m$. If $a=1$, any added edge at the
singleton joins it to the other interval, since it avoids its
base neighborhood, which comprises the two deleted gaps. If
$a\ge2$, one of the first two labels in the shorter interval
is even in the original numbering. Its added edge goes backwards
by $d\in\{L,L+1\}$ to the relative coordinate $n-d+h$, where
$h\in\{0,1\}$. Since $r+2\le d\le m$, this coordinate belongs to
the other interval. Thus no such cut exists.
\hfill$\Box$

This proves Theorem~\ref{thm:edge-minimum}. \hfill$\Box$

\subsection{Proof of the uniqueness theorem}\label{sec:proof-unique}

We use the size formula to determine the graph in the unique cases
and to verify that the comparison graphs in the remaining cases
are extremal.

\subsubsection{Connectivity $1$ and $2$}

First consider graphs of size $n$ or $n+1$. Since every edge lies in
a cycle, the minimum degree is at least two. A connected graph of size
$n$ is therefore $C_s$. At size $n+1$, the degree sum leaves one vertex
of degree four or two vertices of degree three. In the first case the
graph consists of two cycles sharing the vertex of degree four.
Both cycles have length $s$, giving $n=2s-1$. In the second case,
let $u$ and $v$ be the vertices of degree three. Following the edges
through vertices of degree two gives either three internally disjoint
$(u,v)$-paths or two vertex-disjoint cycles joined by a $(u,v)$-path,
with $u$ on one cycle and $v$ on the other. In the latter configuration
every edge of the joining path is a cut edge, contradicting the edge
condition. Thus there are three internally disjoint $(u,v)$-paths.
One of them must pair with both others to form $s$-cycles.
The lengths are therefore $2s-n-1,n+1-s,n+1-s$, as in the construction
with $q_1=2$ in Section~\ref{sec:edge-size-low}. This graph occurs
exactly when $s<n\le2s-2$, and it is $2$-connected.

{\bf Connectivity $1$.}
The size formula and the preceding description give uniqueness for
$n\le2s-1$. For $n\ge2s$, use the construction with $q\ge3$ in
Section~\ref{sec:edge-size-low}. Attach the extra cycles either
at a vertex of largest degree in the initial union or at a vertex of
degree two. The maximum degrees are $2q$ and $2q-2$ when $d=0$,
and $2q-1$ and $2q-2$ when $d>0$.

{\bf Connectivity $2$.}
The description of the graphs of size $n$ and $n+1$ proves uniqueness
for $n\le2s-2$. Suppose next that $n\ge2s-1$ and $q_1\le q_2$.
Use the construction with $q=q_1\ge3$ from Section~\ref{sec:edge-size-low},
with the three $(u,v)$-paths denoted by $P,Q_1,Q_2$ as there.
If one of $P,Q_1,Q_2$ has length at least three, move all attachments
to an edge between two of its internal vertices. This lowers the maximum
degree from $q+1$ to $q$. Otherwise $b=2$ and $L$ is one or two.
For $L=1$, moving the attachments from the sole edge of $P$ to an
edge of $Q_1$ leaves just one vertex of degree $q+1$ instead of two.
For $L=2$, the paths $P,Q_1,Q_2$ all have length two. If $q\ge4$, moving one
attachment to the other edge of the same path lowers the maximum
degree from $q+1$ to $q$.

The last case has $q=3$ and $(n,s)=(7,4)$. Subdivide the three edges
of a triangle in $K_4$ once each. The three $4$-cycles through the
fourth original vertex cover all the edges. This $2$-connected
graph has nine edges and maximum degree three instead of four.

Now let $q_2<q_1$ and use the chain construction from
Section~\ref{sec:edge-size-low}. If $s\ge4$, choose adjacent entry
and exit vertices throughout the chain, then change their distance
to two in one cycle. That cycle contributes one fewer edge with both
endpoints of degree at least three, since only its entry and exit vertices
have such degrees. If $s=3$ and $d=1$, the initial union is a diamond.
Attaching the chain at the two private vertices or at the endpoints of the
common edge gives maximum degree four or five, respectively.

It remains to show uniqueness for $s=3$ and $d=0$ in the chain case,
where $n=2p$ and $p\ge4$. The minimum size is $3p$. An inclusion-minimal
triangle cover has at least $p$ triangles by the edge count and at most
$p+1$ by Lemma~\ref{lem:short-cover}. At the upper end the lemma would
give $2p\le p+3$. Thus the cover consists of $p$ edge-disjoint triangles.
Each triangle has at least two vertices shared with other triangles,
by $2$-connectivity. If $a$ vertices are shared and $c_x$ counts the
triangles through a shared vertex $x$, then
$$
\sum_x(c_x-1)=3p-2p=p,\qquad
2p\le\sum_xc_x=p+a\le2p.
$$
Hence each triangle has two shared vertices and each shared vertex
belongs to two triangles. Their incidence graph is connected and
$2$-regular, so it is a cycle. This determines the extremal graph
uniquely as $C_p$ with one new vertex joined to both endpoints of each edge.

\subsubsection{Connectivity $3$}\label{sec:unique-three}

\paragraph{Triangles and $4$-cycles}

Suppose $s=3$ and $G$ has the minimum size $2n-2$. The proof of
Lemma~\ref{lem:triangles} shows that its triangles form one class
under the equivalence relation generated by sharing an edge.
Order the triangles so that each after the first shares an edge
with an earlier triangle. The first triangle and the steps that
introduce vertices account for $2n-3$ edges. The other steps
therefore introduce just one edge $xy$ in total. This edge is
introduced after all vertices, since otherwise the last vertex
introduced would have degree two in $G$.

Thus $G=T+xy$, where $T$ is a $2$-tree, obtained from a triangle
by successively adding a vertex adjacent to the endpoints of an
existing edge. The triangle introducing $xy$ gives a common
neighbor $z$ of $x,y$ in $T$. Every $2$-tree is $2$-connected,
and each degree-two vertex has adjacent neighbors. Two such
vertices in a $2$-tree of order at least four cannot be adjacent,
since their common neighbor would be a cut vertex. Starting
with the diamond, each addition therefore creates a degree-two
vertex and raises the degree of at most one previous degree-two
vertex. In particular, $T$ has at least two degree-two vertices,
so $x,y$ are precisely those vertices by the minimum degree of $G$.

We prove by induction that $T-z$ is an $(x,y)$-path and that $z$
is adjacent to all its vertices. This holds in the diamond.
In larger order we may assume that $x$ was added last, since
the last vertex has degree two. Its neighbors are $a,z$, say.
The $2$-tree $T-x$ still has $y$ of degree two, and $z$ cannot
have degree two as it is adjacent to $y$. Thus $a$ and $y$ are
its degree-two vertices, with common neighbor $z$. Induction
and the addition of $x$ give the claim. Adding $xy$ closes the
path to form the rim of the wheel. This proves uniqueness for $s=3$.

Now let $s=4$. At order four the graph must be $K_4$. At order five
the minimum size is eight and the minimum degree is three, so the
complement consists of two independent edges and an isolated vertex.

At order seven the minimum size is eleven. Let $v$ be the unique
vertex of degree four, let $A=N(v)$, and let $\{x,y\}$ consist of
the two remaining vertices. Write $t=e(G[A])$ and let $q$ be $1$ if
$xy$ is an edge and $0$ otherwise. Counting edges between $A$ and
$\{x,y\}$ gives $8-2t=6-2q$, so $t=q+1$. An edge $ab$ lies in a
$4$-cycle exactly when an edge joins $N(a)\setminus\{b\}$ to
$N(b)\setminus\{a\}$.

If $q=0$, the endpoints of the single edge $ab$ in $A$ must have
different neighbors in $\{x,y\}$, since each of the other two
vertices in $A$ is adjacent to both $x,y$. The other neighbor
sets of $a,b$ are then $\{v,x\}$ and $\{v,y\}$, with no edge
between them. Hence $q=1$ and $t=2$. The two edges in $A$ cannot
meet at a vertex $b$, for then $vb$ lies in no $4$-cycle.
Consequently $G[A]$ is a matching and every vertex of $A$ has
one neighbor in $\{x,y\}$. Each matching edge has one end adjacent
to $x$ and one to $y$, since otherwise the other neighbor sets
of its endpoints both equal $\{v,x\}$ or both equal $\{v,y\}$.
This specifies $G$.

For even $n=2m\ge6$, compare $P_m$ with $M_{2m}$ from
Section~\ref{sec:size-three}. In either graph, the matching edges
along an interval of $t$ consecutive columns form two paths.
Together with the endpoint rungs they give a \emph{rectangle}
of length $2t$. Varying the interval covers every edge at each
even length from four to $2m$. The prism is bipartite exactly
when $m$ is even, and $M_{2m}$ exactly when $m$ is odd.
For odd $n=2m+1\ge9$, apply the one-vertex operation of
Section~\ref{sec:size-three} to each graph. This preserves
bipartiteness in the bipartite example by giving the new vertex
the same color as $a$, and the other example still contains an
odd cycle. Thus uniqueness for $s=4$ holds exactly at orders
four, five and seven.

\paragraph{Cycle lengths at least five}

By the minimum-size theorem, the extremal size here is $\ceil{3n/2}$.
We use the constructions of Section~\ref{sec:size-three}.

Expanding a cubic vertex $x$ into a triangle means replacing
$x$ by a triangle and attaching its three former neighbors to
distinct triangle vertices. The resulting graph is simple. All other
old vertices keep their degrees, and the three new vertices have
degree three. Suppose the original graph is $3$-connected, and delete
at most two vertices from the expanded graph. If the triangle survives
intact, contracting it gives the connected graph obtained from the
original graph by the same deletions. Since the triangle is connected,
the expanded graph also remains connected in this case.

If exactly one triangle vertex is deleted, the other two remain
adjacent. They have distinct old neighbors, and at most one old vertex
is deleted, so at least one of the two edges to their old neighbors
remains. If two triangle vertices are deleted, no old vertex is
deleted, and the remaining triangle vertex retains its edge to its old
neighbor. In both cases the surviving old vertices induce the graph
obtained from the original graph by deleting $x$ and at most one other
vertex. This graph is connected by $3$-connectivity, and the surviving
part of the triangle is joined to it. Thus the expanded graph is
$3$-connected.

Each cycle through $x$ gains one edge by using the triangle
edge joining its two attachments. Thus a family of cycles
through $x$ that covers all the old edges and uses all three
incident edge pairs at $x$ gives a covering family one edge
longer in the expanded graph.

\paragraph{Orders five to seven.}
For order five and $s=5$, an extremal graph has eight edges
and minimum degree three. Its complement is therefore two
independent edges and one isolated vertex. This is uniquely
the wheel of order five.

For order six and $s=5$, an extremal graph is cubic. Its
complement is a simple $2$-regular graph on six vertices,
hence either a $6$-cycle or two disjoint triangles. The
corresponding cubic graphs are the triangular prism and
$K_{3,3}$. Only the triangular prism contains a pentagon.

For $n=7$, expand a rim vertex $x$ of the wheel of order five.
Write the rim as $xabcx$ and let $z$ be the center. The $4$-cycles
$$
xabcx,\qquad xazcx,\qquad xabzx,\qquad xzbcx
$$
cover all old edges and use all three incident edge pairs at $x$.
The Hamiltonian cycles obtained by replacing one rim edge by the
two-edge path through $z$ have the same properties. In the expanded
graph, the $4$-cycles give covering pentagons and the Hamiltonian
cycles give covering $6$-cycles by using one triangle edge at $x$.
Using the two-edge path in the triangle instead gives covering
$7$-cycles. This graph has three triangles, namely the two old
triangles avoiding $x$ and the new triangle. Since $H_7$ from the
size proof has two triangles, the graphs are nonisomorphic.

\paragraph{Even order and longer lengths.}
At even order $n=2m\ge8$, the prism and antipodal graph cover
all even lengths and differ in bipartiteness, as for length four.

For $m<s\le2m-1$ with $s$ odd, the size proof uses a
triangle-free graph. A triangle cannot wind around $m\ge4$ columns,
and two link edges in one triangle cannot cross the same link
because the edges over a link form a matching. For a second graph,
let $p=m-1$ and
take the prism $P_p$ if $p$ is even and the antipodal graph
$M_{2p}$ if $p$ is odd. Expand a vertex $x$ into a triangle.
The winding cycles with $q=s-m$ chosen columns have length
$s-1$ and the required parity. Since $1\le q\le p$, we
can require the column of $x$ among the chosen columns,
so both starting choices pass through $x$ and together
cover every matching edge. For a specified rung, choose
its column and the starting vertex that gives a cycle
through $x$. Thus all the old edges are covered by
$(s-1)$-cycles through $x$.

Choosing the column of $x$ and using both starting choices
gives both pairs at $x$ that contain its rung. For the pair
of matching edges at $x$, choose the $q$ columns to avoid
the column of $x$ if $q<p$. If $q=p$, use a rectangle of
length $2p=s-1$ in which the column of $x$ is an interior
column. The expansion argument now gives covering $s$-cycles.
The expanded graph contains a triangle.

\paragraph{Pentagons.}
For switched inner layers we use the deletion criterion preceding
Lemma~\ref{lem:ec3-contractions} in Section~\ref{sec:two-layer-criterion}. Two outer deletions leave a path meeting
every new inner component if the switch merges two residue cycles
or makes the inner layer a single cycle.

For $m\ge6$, first compare $J(m,2)$ with the graph $Q_m$ obtained by
the inner switch
$$
v_0v_2,\ v_3v_5\quad\longmapsto\quad v_0v_3,\ v_2v_5.
\qquad\text{(P)}
$$
Its inner edges form a Hamiltonian cycle. If $m$ is even the
switch joins the two parity cycles. If $m$ is odd it reconnects
the two paths obtained by cutting the original inner cycle.
Thus $Q_m$ is $3$-connected. All $D_i$ except $D_0,D_3$
survive. An outer edge has two consecutive starts, and a spoke
has two starts differing by two, so neither loses all its
cycles. The new inner edges are covered by
$$
v_0v_3v_1u_1u_0v_0,
\qquad
v_2v_5u_5u_4v_4v_2.
\qquad\text{(P')}
$$
Hence both graphs have every edge in a pentagon.

For $m=6$, the original graph has inner triangles and $Q_m$
has none. For $m\ge7$, every edge of $J(m,2)$ belongs to at
most two pentagons. Indeed, a pentagon using spokes uses
exactly two, with layer path lengths $(2,1)$ or $(1,2)$.
In $J(m,2)$ only $(2,1)$ occurs, with the longer path in the
outer layer, giving the $D_i$. The only pentagons entirely
in a layer are the two inner pentagons when $m=10$. In
$Q_m$ the spoke $u_1v_1$ is in the retained $D_1,D_{m-1}$
and in the first pentagon of (P'). This proves nonisomorphism.

For $n=2m-1$ with $m\ge6$, compare $J^-(m,2)$ with
$Q_m/v_0v_3$. The latter graph is simple and $3$-connected by
Lemma~\ref{lem:ec3-contractions}. In $Q_m$, the surviving cycles
$D_i$, $i\ne0,3$, cover all edges of $J(m,2)$ that remain.
Each uses at most one of $v_0,v_3$, and the second cycle in (P')
avoids both. Hence the contracted graph has covering pentagons.

For $m=6$ or $8$, $J^-(m,2)$ has an inner triangle, whereas
$Q_m/v_0v_3$ is triangle-free. Indeed, $Q_m$ is triangle-free
and has no $4$-cycle through $v_0v_3$ because its two layers have
length $m$ and the outer indices $0,3$ are nonconsecutive.

For the other values of $m$, count pentagons through the unique
vertex of degree four. A pentagon through this vertex lifts to
a pentagon containing exactly one end of the contracted edge or
a $6$-cycle containing that edge, according to whether the two
incident edges of the pentagon lift to the same end or to different
endpoints. The lift is unique because the contracted endpoints have no common
neighbor. A cycle of length at most six in either parent graph
that uses spokes has exactly two, since four spokes would require
at least four layer edges.

In $J(m,2)$, exactly two pentagons contain exactly one of $v_0,v_2$,
namely $D_{-2}$ and $D_2$. A two-edge inner path has endpoint
indices differing by four, so cannot close with one outer edge.
Any inner pentagon meeting these vertices uses $v_0v_2$. For $m\ge9$, a $6$-cycle containing $v_0v_2$ must
be an inner cycle. A $6$-cycle with two spokes would have an inner
path of length $b\in\{1,2,3\}$ whose endpoint indices differ by
$2b$ modulo $m$, up to sign. Neither of the two outer paths
between such indices has length $4-b$. Thus there are at most three pentagons through
the merged vertex for $m\ge9$. For $m=7$, the same calculation
permits only $b=3$, and there are three inner three-edge paths
through $v_0v_2$. The contracted graph therefore has five such
pentagons.

In $Q_m$, the two pentagons $D_{-2}$ and $D_1$ contain just one
of $v_0,v_3$. Two $6$-cycles through $v_0v_3$ use the outer
path $u_0u_1u_2u_3$ or the inner path $v_0v_3v_1v_{m-1}$,
together with the requisite spokes and closing edge. For $m=7$,
two more use the inner paths $v_5v_0v_3$ and $v_2v_5v_0v_3$,
with outer paths of lengths two and one, respectively. Hence
there are at least four pentagons through the merged vertex for
$m\ge9$, and at least six for $m=7$.

For orders nine and ten, use a graph $B$ obtained from $K_{3,3}$
by expanding two vertices in one part into triangles on
$a_1,a_2,a_3$ and $b_1,b_2,b_3$.
Call the remaining vertex of that part $z$ and the opposite
part $\{x_1,x_2,x_3\}$, with attachments $a_i x_i,b_i x_i$.
Every edge of $B$ lies in a pentagon obtained from a $4$-cycle
of $K_{3,3}$ through $z$ and one vertex to be expanded. These
$4$-cycles use every pair of edges at each expanded vertex.
The triangle-free comparison graph of order ten is $J(5,2)$.

At order nine, contract $zx_1$ to $w$ in $B$. Deleting $z,x_1$ from the parent leaves
the two triangles joined by the disjoint paths $a_i x_i b_i$
for $i=2,3$. This is $2$-connected, so the contraction is
$3$-connected. The pentagons
$$
wa_1a_2a_3x_3w,\quad wa_1a_3a_2x_2w,\quad wx_2a_2a_3x_3w
$$
and their counterparts using $b_i$ cover every edge. The two
expanded triangles survive the contraction. The comparison graph
$J^-(5,2)$ is triangle-free because $J(5,2)$ has neither triangles
nor $4$-cycles.

\paragraph{The remaining short lengths.}
Let $3\le j\le m-2$ and $2j\ne m$. As before, let $g=\gcd(m,j)$
and $L=m/g$. Starting with $J(m,j)$, make the switch
$$
v_0v_j,\ v_1v_{j+1}
\quad\longmapsto\quad
v_0v_1,\ v_jv_{j+1},
\qquad\text{(S)}
$$
and call the result $R(m,j)$. If $g>1$, this joins two inner
residue cycles. If $g=1$, it leaves one inner Hamiltonian
cycle because the new edges join the two paths produced by
removing the old edges. The connectivity criterion preceding
Lemma~\ref{lem:ec3-contractions} in Section~\ref{sec:two-layer-criterion}
therefore applies.

All cycles (D) except $D_0,D_1$ survive. Each outer edge has
at least three starts, and the two starts for a spoke differ
by $j$, so every outer edge and spoke retains a cycle.
The new edges are covered by cycles whose inner paths are
$$
v_0v_1v_{1-j},\qquad
v_{2j}v_jv_{j+1},
\qquad\text{(S')}
$$
with endpoint spokes and the forward outer paths of length
$j-1$ from $1-j$ to $0$ and from $j+1$ to $2j$, respectively.
All these cycles have length $j+3$.

At even order, the short odd lengths $7\le s\le m$ have
$j=s-3$ even and $j\le m-3$.
Unless $L=4$, $J(m,j)$ has no $4$-cycle, while $R(m,j)$ has
the $4$-cycle through the new inner edge $v_0v_1$ and its
outer counterpart. To verify the first claim, a $4$-cycle
with spokes must use two spokes and adjacent endpoints in
both layers, requiring $j=1$ or $m-1$. A $4$-cycle without
spokes must be an entire inner or outer cycle.

The case $L=4$ admits a common distinction for both parities of
order. Write $m=4g$. Then $j=g$ or $3g$, and $g\ge2$. Reflecting the indices by
$i\mapsto1-i$ if necessary, we may take the inner step to be $g$.
The $4$-cycles of $J(m,j)$ are exactly its $g$ inner cycles.
The $4$-cycles of $R(m,j)$ are its $g-2$ untouched inner cycles
and the two squares formed by the new inner edges $01,g(g+1)$
and their outer counterparts. Indeed, a $4$-cycle with spokes
must use one edge in each layer. Only the two new inner edges
have consecutive indices.

Delete all vertices belonging to these $4$-cycles. In $J(m,j)$
the remaining graph is the outer $m$-cycle. In $R(m,j)$ the
remaining vertices are
$$
\{u_i:i\notin\{0,1,g,g+1\}\}
\ \cup\ \{v_{2g},v_{3g},v_{2g+1},v_{3g+1}\}.
\qquad\text{(R)}
$$
The vertex $u_{2g+1}$ retains all three neighbors
$u_{2g},u_{2g+2},v_{2g+1}$, also when $g=2$.
Thus the remaining graph is not $2$-regular, proving
nonisomorphism at even order.

We record the odd-order consequence now. In $J(m,j)/v_0v_j$
and $R(m,j)/v_0v_1$, the merged vertex $w$ is the unique vertex
of degree four. The first graph has one triangle $T$, formed
from the contracted inner square. The second also has one
triangle $T$, formed from the square at outer indices $0,1$. Let $W$ be the set of vertices
lying in $4$-cycles that avoid $w$. Such cycles are exactly
the parent $4$-cycles avoiding both contracted endpoints. Delete
$W\cup V(T)$. The first graph again leaves the outer $m$-cycle,
whereas the second leaves precisely (R), containing a vertex
of degree three. This also distinguishes the odd-order graphs.

At odd order $2m-1$, for $3\le j=s-3\le m-2$ and $2j\ne m$,
compare $J^-(m,j)$ with $R(m,j)/v_0v_1$. Its inner component has length at least five
when $g=1$, and at least six when $g>1$, so the contraction
is simple and $3$-connected. The retained cycles $D_i$,
$i\ne0,1$, contain at most one of $v_0,v_1$ and therefore
survive unchanged. They cover every original edge that remains.
The other new edge, $v_jv_{j+1}$, retains its cycle (S'),
whose inner vertices $v_{2j},v_j,v_{j+1}$ cannot include both
$v_0,v_1$. Thus the second graph also has every edge in an $s$-cycle.

Each graph has exactly one vertex of degree four, namely its
merged vertex. If $L\ge5$, the merged vertex of the first
graph belongs to no triangle because the original graph has no
triangle or $4$-cycle through the contracted edge. The
second merged vertex belongs to the triangle with $u_0,u_1$.
If $L=3$, the first graph has its $g$ inner triangles and no
others. The switch merges two of them into a $6$-cycle, and
the subsequent contraction creates just the one triangle
with $u_0,u_1$. Thus the second graph has $g-1$ triangles.

For $L=4$, the deletion argument (R) distinguishes the two
contracted graphs.

The excluded half-step case $m=2j$ has a useful separate
construction. Let $A_j$ have the outer cycle and all spokes,
and let its inner edges consist of the antipodal matching
$v_i v_{i+j}$ together with the matching
$v_{2a}v_{2a+1}$. If $j$ is even its inner components are
$4$-cycles, each consisting of an adjacent pair and its
antipodes. If $j$ is odd the inner edges form one Hamiltonian
cycle. For the latter assertion, two successive matching
steps send an even index $2a$ to $2a+j+1$, and
$\gcd((j+1)/2,j)=1$.

We verify $3$-connectivity of $A_j$ using the criterion preceding
Lemma~\ref{lem:ec3-contractions} in Section~\ref{sec:two-layer-criterion}. If $j$ is even, the longer outer interval
after two outer deletions has at least $j-1$ vertices, while
an interval missing an adjacent pair and its antipodes has
at most $j-2$ vertices. If $j$ is odd, the inner layer is
one cycle. The cycles (D), using the antipodal
inner edges, cover all outer edges, spokes and antipodal
edges. Each other inner edge $v_i v_{i+1}$, $i$ even, is
covered using the inner path
$$
v_i v_{i+1}v_{i+j+1},
\qquad\text{(A)}
$$
its endpoint spokes, and the backward outer path of length
$j-1$ from $i$ to $i+j+1$. The resulting length is $j+3$.

For the present even-order odd-length case $j$ is even and
$j\ge4$. Compare $A_j$ with $J(2j,2)$ from the size proof.
The latter graph has pentagons. In the former graph, a
pentagon with two spokes would require an inner edge at
outer distance two or an inner two-edge path at outer
distance one, whereas its possible nonzero distances are
$1,j$ for one edge and $j-1$ for two edges. Its layers have
no pentagons.

When $m=2j$, compare $J(2j,2)/u_0u_1$ from the size proof
with $A_j/v_0v_1$. Its inner
component has length at least four, so the contraction is
simple and $3$-connected. Every antipodal cycle (D)
survives. A cycle (A) for a remaining adjacent matching
edge has even start $i\ne0$ and inner vertices
$i,i+1,i+j+1$. This set omits $0$ for even $j$ and $1$ for odd $j$. Thus these cycles also survive.
When $j\ge4$, the first contracted graph is triangle-free,
since $J(2j,2)$ has no triangle and no $4$-cycle containing
its contracted outer edge. The second has the triangle on
its merged vertex and $u_0,u_1$. When $j=3$, the first has
its two inner triangles, whereas the second has exactly
that one triangle (its inner cycle had length six).

\paragraph{The remaining long lengths at odd order.}
Write $n=2m-1\ge9$ and $m+2\le s\le2m-1$. The size proof
contracts a rung in a prism or antipodal graph on $m$ columns.
For a second graph, we contract a matching edge $e$ between the
first and last columns. Use the prism $P_m$ when $s$ is odd.
When $s$ is even, use $P_m$ if $m$ is even and $M_{2m}$ if
$m$ is odd.

The endpoints of $e$ have no common neighbor. Deleting them leaves
the ladder on the $m-2$ interior columns together with a path
through the two surviving vertices in the boundary columns,
using the other matching edge over the same link as $e$.
This path joins two distinct vertices of the interior ladder,
so the remaining graph is $2$-connected. Thus the contraction
is simple and $3$-connected.

If $s$ is odd, set $t=(s+1)/2$. The rectangles on $t$
consecutive columns containing $e$ cover every edge of the
prism. To see this, label the endpoints' columns $0,1$. The
starts $-(t-2),\ldots,0$ cover $2t-3=s-2\ge m$ consecutive
links and $2t-2$ consecutive rung positions. These rectangles
contract to covering $s$-cycles.

If $s$ is even, label the columns containing the endpoints of $e$
by $0$ and $1$. Require the winding cycle to use the other edge of
the matching between columns $0$ and $1$. Set $q=s-m$, so $2\le q\le m-2$ and its parity is as
required. Choose $q-1$ columns outside $\{0,1\}$ and include
exactly one of $0,1$ among the rung columns. The cycle visits
exactly one end of $e$, so it remains an $s$-cycle. Switching
the choice between columns $0$ and $1$ interchanges the
edges used at every other link, because the two cycles leave
column $1$ in opposite layers and subsequently make the
same rung choices. Varying the chosen columns covers every
rung as well.

At $m\ge5$ the parent graphs are triangle-free and their only
$4$-cycles are the rectangles on two columns. A cycle with no
rung must wind around the cycle of columns. A cycle with one rung and two other edges would
traverse a link and immediately return along it, which
would repeat an edge. A cycle with one rung and three other
edges would project to a closed walk of length three on the
cycle of columns, which is impossible. Rungs form a matching,
so the only remaining short cycles are the stated rectangles.
Each rung belongs to two $4$-cycles, whereas a matching edge belongs
to one. The two contractions have two and one triangles,
respectively, so they are nonisomorphic.

\subsubsection{Connectivity $4$}

By Section~\ref{sec:size-four}, every extremal graph is
$4$-regular, and $C_n^2$ is extremal. For $n=5,6$ its degree
sequence determines $K_5$ or the complement of a perfect matching.
For $n=7$ its complement is $C_7$ or $C_3\cup C_4$. The latter
gives a three-vertex cut. Hence $C_n^2$ is uniquely extremal
for $n\le7$.

\paragraph{Triangles}

Let $n\ge8$ and suppose that every edge of a $4$-regular,
$4$-connected graph $G$ is in a triangle. Fix $v\in V(G)$.
For each $u\in N_G(v)$, a triangle through $uv$ gives $u$ a neighbor
in $G[N_G(v)]$. If some $u$ has degree three in $G[N_G(v)]$,
then $4$-regularity gives
$$
N_G(v)\setminus\{u\}=N_G(u)\setminus\{v\}.
$$
Let $S$ be this common set of three vertices. The edge $uv$ is a
component of $G-S$, and $n-5>0$ vertices lie outside that component,
contradicting $4$-connectivity. Thus every vertex of $G[N_G(v)]$
has degree one or two. Since $|N_G(v)|=4$, the possible induced
graphs are $2K_2$, $P_4$ and $C_4$.

The last form is impossible. If $G[N_G(v)]=abcda$, each of $a,b,c,d$
has one neighbor outside these five vertices. Triangle coverage of
these four additional edges forces their outside endpoints either all
to coincide, giving an octahedral component, or to form two equal
pairs on adjacent vertices of $abcda$. In the latter case deleting
the two outside endpoints disconnects $G$. Thus every neighborhood is
$P_4$ or $2K_2$.

Let $I$ be the spanning subgraph of $G$ whose edges are precisely
those lying in exactly two triangles of $G$. For $u\in N_G(v)$, the
number of triangles containing $uv$ is the degree of $u$ in $G[N_G(v)]$.
If $G[N_G(v)]=P_4$, the two neighbors of $v$ in $I$ are the two
internal vertices of this path, which are adjacent in $G$. If
$G[N_G(v)]=2K_2$, then $v$ is isolated in $I$. Hence $I$ is a union
of cycles and isolated vertices. A cycle of length at least
five in $I$ forces all edges of its square, which already give degree
four, so connectedness yields $G=C_n^2$. A $4$-cycle in $I$ forces
a $K_4$, impossible in either allowed neighborhood type. A triangle
$abc$ in $I$ has three distinct additional common neighbors
$x_{ab},x_{bc},x_{ca}$, since any equality would give a $K_4$. Regularity
then forces every neighbor of $abc$ to lie among these six vertices.
Deleting the three $x$-vertices separates $abc$ from another vertex,
contradicting $4$-connectivity.

Consequently either $G=C_n^2$ or $E(I)=\varnothing$. In the latter case
every edge lies in exactly one triangle, so the number of triangles
is $e(G)/3=2n/3$ and $3\mid n$. This proves uniqueness when
$3\nmid n$.

For $n=3m\ge9$, a second extremal graph is the line graph of
$K_{3,3}$ when $m=3$, and of $C_m\square K_2$ when $m\ge4$.
A line graph has the edges of its original graph as vertices, with
adjacency when the edges share an end. Our line graphs are
$4$-regular, have order $3m$, and every edge lies in a triangle.
Their neighborhoods are $2K_2$, whereas those of $C_n^2$ are $P_4$.

To check $4$-connectivity, it suffices to show that deleting at most
three edges from either original cubic graph leaves all remaining
edges in one component. Every cut of size at most three in either
graph isolates a single vertex. In the prism, index each row by
$V(C_m)$. For $X\subseteq V(C_m)$, let $\tau(X)$ be the number of
edges of $C_m$ with exactly one endpoint in $X$. If a vertex set in
the prism has index sets $A$ and $B$ in its two rows, its edge
boundary has size
$$
\tau(A)+\tau(B)+|A\mathbin{\triangle}B|.
$$
The first two terms count boundary edges within the rows, and the
third counts the rungs with exactly one endpoint in the set. Every
nonempty proper subset of $V(C_m)$ has at least two boundary edges
in $C_m$. Thus, if the boundary has size at most three, one of the two
rows is empty or full. Taking the complementary vertex set if needed
gives an empty row. The other row cannot be full
since $m\ge4$, and the boundary formula forces it to be a singleton. For $K_{3,3}$ the boundary
of a nonempty proper set with part sizes $a,b$ is $3a+3b-2ab$, which is at least four
unless the set or its complement is a single vertex. This proves
the required connectivity and nonuniqueness. \hfill$\Box$

\paragraph{Longer cycles}

For $n=8$, use $K_4\mathbin{\square}K_2$. After at most three
vertex deletions, both complete layers remain nonempty and
some joining edge survives. Two joining edges and paths of
lengths $p,q\in\{1,2,3\}$ between their endpoints in the layers
give cycles of lengths $p+q+2$. The symmetries of the graph
therefore cover both edge types for every $4\le s\le8$.
A joining edge lies in no triangle, distinguishing this
graph from $C_8^2$.

Let $n\ge9$ be an integer and choose $d\in\{3,4\}$ with $2d+2\le n$.
Define $X(n,d)$ to be the graph with vertex set
$\{0,1,\ldots,n-1\}$ in which two distinct vertices $i,j$
are adjacent if and only if
$$
j-i\equiv 1,-1,d,\text{ or }-d\pmod n.
$$
It is $4$-regular and $4$-connected. In fact, a separating
set of at most three vertices leaves at most three intervals
of the spanning cycle, so some component is a single interval
$A=\{0,\ldots,a-1\}$. Any vertex in another component and
its four neighbors all lie outside $A$, so $n-a\ge5$.
Besides $a,n-1$, the interval $A$ has two more neighbors
outside it. Use $d,n-d$ if $a=1$, $d,d+1$ if $2\le a<d$,
and $n-3,n-2$ if $a\ge d$. In the last case they are joined
to $d-3,d-2$, respectively. Thus the separating set would
have at least four vertices.

The edge $01$ lies in no triangle because its endpoints have respective
neighbor sets $\{1,n-1,d,n-d\}$ and
$\{0,2,1+d,n+1-d\}$, which are disjoint. Hence $X(n,d)$
is distinct from $C_n^2$. If an $s$-cycle in $X(n,d)$ contains an
edge of step $1$ and an edge of step $d$, its rotations cover every
edge of $X(n,d)$. Thus every edge lies on an $s$-cycle.

For even $s$, use $X(n,3)$. Start with $01230$. From an
$\ell$-cycle on $0,\ldots,\ell-1$ containing the edge
$(\ell-2)(\ell-1)$, replace that edge by the path
$\ell-2,\ell+1,\ell,\ell-1$. The new cycle retains $01,03$
and has the last two indices adjacent, so the step can
be repeated up to any even length at most $n$.

For odd $s$ and $n\ge10$, use $X(n,4)$. The cycles
$012340$ and $01562340$ have lengths five and seven.
Each uses the interval $0,\ldots,\ell-1$ and contains
the two edges $(\ell-4)(\ell-3)$ and $(\ell-2)(\ell-1)$.
Replace each of these edges $xy$ by the path
$x,x+4,y+4,y$. This adds the next four indices and
reproduces the same two edges on the last four indices.
The resulting cycle contains both step types. This gives
every odd length from five to $n$. For $n=9$, the cycles
$036780$, $01234560$ and $0321456780$ in $X(9,3)$ give
lengths five, seven and nine. This completes the
classification at connectivity $4$. \hfill$\Box$

\subsubsection{Connectivity $5$ at orders ten and above}

In each case we give a second graph with the degree sequence in
Section~\ref{sec:size-five}. It is therefore extremal once
$5$-connectivity and the required cycles are verified.

\paragraph{Triangles}

First let $n=2m\ge12$. In $Y_m$ from
Section~\ref{sec:size-five-triangles}, replace $u_0v_0,u_2v_2$
by $u_0v_2,u_2v_0$. Every $S_i$ survives, each remaining edge retains
a displayed triangle, and each new edge forms a triangle with $u_1$.
Each removed edge was in two triangles and each new edge is in one.
The removed edges are disjoint, as are the new edges, so the switch
decreases the triangle count by two.

After at most four vertex deletions, it suffices to replace any
surviving edge of $Y_m$ that the switch removed. If both $v_0,v_2$
survive, use the new cross edges and $v_0v_2$. If neither survives,
there is no edge to replace. By symmetry suppose only $v_0$ is
deleted. If $u_2$ survives, replace $u_2v_2$ through $u_1$ or
$u_3$ if either survives. If both are deleted, at most one
further vertex is deleted, so one of the internally disjoint
paths $u_2v_1u_0v_2$ and $u_2v_3u_4v_4v_2$ survives. Thus the
new graph is $5$-connected.

For $n=10$, use $Q=C_{10}^2+\{04,26,18,37,59\}$. The added
edges form a perfect matching of cyclic distance four except for
$18$, whose distance is three. Lemma~\ref{lem:cycle-power} gives
triangles through all edges. A cut of at most four vertices in
the base square must leave two intervals separated by gaps of
length two. If the shorter interval has one vertex, its unique
neighbor joined to it by an added matching edge is in the other
interval. If it has two vertices, at least one is incident with an
added matching edge of cyclic distance four, since vertices $1$ and
$8$ are nonconsecutive on $C_{10}$. The other endpoint of this
matching edge lies in the other interval. If both intervals have three vertices,
there are no matching edges within the intervals and six
survivors cannot all be matched to the four deleted vertices.
Hence $Q$ is $5$-connected.

In a square of a cycle of order at least seven, the triangles
are the triples of cyclically consecutive vertices. Indeed, among
the three gaps between vertices of a triangle, one has length
at least three. The other two gaps must have length one because
the endpoints of the long gap are adjacent. Thus the base square has
ten triangles, and the distance-four edges add one triangle each
while $18$ adds two. This gives sixteen triangles in $Q$. In
$Y_5$ the fifteen displayed triangles are all the triangles.
Neither layer contains a triangle, and any triangle meeting both
layers uses an outer or an inner edge with the common neighbor
specified by the display.

For odd $n=2m+1$, repeat the matching extension for $Y_m$ with
$$
M_1=\{u_{-2}u_{-1},u_1u_2,v_{-1}v_1\}
$$
in place of $M_0$. The two common-neighbor pairs are now
$\{v_{-2},v_{-1}\}$ and $\{v_1,v_2\}$, so the same criterion
gives $5$-connectivity. The remaining outer and central cross
edges retain displayed triangles, as do the edges in $S_i$ for
$i\ne0$. The two remaining edges of $S_0$, namely $u_0v_{-1}$
and $u_0v_1$, lie in triangles with $u_{-1}$ and $u_1$,
respectively. Each end of $M_1$ has a cross neighbor among the
other endpoints, giving triangles
through the new vertex. The unique degree-six vertex has six
edges in its neighborhood in $Z_0$ (five cross edges and $u_0u_1$).
For $M_1$ its neighborhood has four cross edges and, only if
$m=5$, the edge $u_{-2}u_2$. Thus these graphs are nonisomorphic.

\paragraph{Longer cycles}

For even $n\ge10$, replace $05,49$ in $E_n$ from
Section~\ref{sec:size-five-long} by $04,59$.
The new added edges are still a perfect matching. All have cyclic
distance four or five, so Lemma~\ref{lem:cycle-power} gives the
prescribed cycles. The original added edges lie in no triangles,
and the two new edges each form a triangle. A triangle cannot
contain two matching edges, so the triangle counts distinguish
the graphs.

For connectivity, use relative coordinates $[0,a-1]$ and
$[a+2,n-3]$ for the intervals separated by a possible cut in the
base square, with $a+2\le n/2$. If $a\le2$, all matching edges
from the shorter interval reach the other, since their lengths
are at least four. If $a\ge3$, consider the directions of the
matching edges at its first two vertices in the original cyclic
order. The directions alternate in $E_n$, with even vertices
pointing forward. The switch reverses the directions at $4,5$
only. Thus one of the first two vertices points backward unless
they are $5,6$, when the third vertex $7$ points backward by
five. In either case there is a backward edge of length $\ell$
from position $h$ with $\ell-h\ge3$, and its other end is at
position $n-\ell+h\in[a+2,n-3]$. Thus no such cut separates
the new graph.

For odd $n\ge11$ and $4\le s<n$, in the construction of $B_n$ use
the matching edges starting at $0,2,6$ in place of $0,2,4$.
The new neighbor set is $X_1=\{0,2,5,6,7,11\}$ read modulo $n-1$.
Each vertex of $X_1$ has another within cyclic distance four,
so the connectivity and cycle argument for $B_n$ applies.
The new degree-six vertex distinguishes the graphs. Its
neighborhood has only base edges in either graph, because
the corresponding matching edges were removed. The set $X_1$
contains the triangle on $5,6,7$, whereas $X_0$ contains
no three cyclically consecutive vertices.

For odd $n=2m+1$ and $s=n$, replace the added edges $0m$ and
$2(m+2)$ in $A_n$ by $0(m+2)$ and $2m$, with cyclic distances
$m-1,m-2$. Each new edge can be closed by a spanning path in the
square, so every edge still belongs to a Hamilton cycle.
By the interval calculation in the proof of
Lemma~\ref{lem:matching-on-power}(1), every edge of cyclic distance
$m$ from the shorter surviving interval of a vertex cut of size four in
the square reaches the other interval. All vertices except
$0,2,m+2$ still have such an edge. These exceptions are pairwise
nonconsecutive, so a shorter interval of order at least two
has a crossing edge. An interval of order one also has a
crossing edge since all added distances are at least three.
Thus the new graph is $5$-connected.

The unique degree-six vertex $m$ has four base neighbors in two
adjacent pairs. Its two extra neighbors $0,2m$ are adjacent
in $A_n$. After the switch they are $2,2m$, and $2m$ is isolated
in the neighborhood of $m$, since its cyclic distance to every
other vertex there is at least three and its sole added neighbor
is $m$. This distinguishes the two graphs.

\subsubsection{The four smallest orders at connectivity at least $5$}

\begin{lemma}\label{lem:uniq-dense-complements}
Let $G=\overline H$ have order $n$.
\begin{enumerate}
\item If $\Delta(H)\le2$ and $n\ge8$, then $G$ is $(n-3)$-connected if and only if $H$ has no component $C_4$. In this case $G$ is edge-pancyclic.
\item If $\Delta(H)\le3$ and $n\ge8$, then $G$ is $(n-4)$-connected if and only if $H$ contains no $K_{2,3}$. When this condition holds and $n\ge11$,
$G$ is edge-pancyclic.
\end{enumerate}
\end{lemma}

{\bf Proof.}
Let $d$ denote the bound on $\Delta(H)$. If deleting fewer than
$n-d-1$ vertices disconnects $G$, partition the surviving vertices
into two nonempty sets with no edge of $G$ between them. In $H$ they
form the parts of a complete bipartite subgraph, each of order at
most $d$, with at least $d+2$ vertices in total. This forces a
component $C_4$ for $d=2$ and a $K_{2,3}$ for $d=3$. Conversely, the vertices of a forbidden
subgraph induce a disconnected subgraph of $G$.

For edge-pancyclicity, fix an edge $e$ of $G$. Its endpoints have at
least $n-2-2d>0$ common neighbors, so $e$ lies in a triangle.
Suppose that a cycle $C$ through $e$ has length $\ell<n$ and that
no outside vertex can be inserted into an edge of $C-e$. Number
the vertices of the path $C-e$ in order. For each outside vertex,
its neighbors in $H$ on the path form a vertex cover of the path
of size at most $d$. Let $h=n-\ell$. We have $\ell\le2d+1$ by
considering the disjoint edges in positions $12,34,\ldots$.

The remaining bounds depend on the length of $C$.
\begin{itemize}
\item For $\ell=3$, at most $d$ outside vertices meet the middle
vertex, and all others meet both endpoints. Thus $h\le2d$.
\item For $\ell=4$, each cover has at least two vertices, so
$2h\le4d$. If equality holds, all four path vertices have $d$
outside neighbors in $H$, and all covers have size two. Every
cover of size two containing $1$ contains $3$. This gives a
forbidden $K_{2,d}$, so $h<2d$.
\item For $\ell=5$, the sole cover of size two is $\{2,4\}$, and
at most two outside vertices can use it. Thus $h\le2$ if $d=2$.
If $d=3$, counting edges from the path to the outside gives
$3h-2\le15$.
\item For $\ell=6$ and $d=3$, a cover of size three chooses one
end of each of $12,34,56$. Choosing $3$ forces $5$ to cover $45$,
and choosing $4$ forces $2$ to cover $23$. Each of the pairs
$\{3,5\},\{2,4\}$ occurs for at most two outside vertices, so
$h\le4$.
\item For $\ell=7$ and $d=3$, the sole cover of size three is
$\{2,4,6\}$, so $h\le2$.
\end{itemize}
Every bound contradicts $h=n-\ell$ in the corresponding range.
We can therefore extend the cycle one vertex at a time while
keeping $e$. \hfill$\Box$

\begin{proposition}\label{prop:uniq-dense}
Let $k\ge5$ and $k+1\le n\le k+4$. For every prescribed length,
the extremal graph is unique precisely when $n=k+1$ or $n=k+2$.
\end{proposition}

{\bf Proof.}
For $n=k+1$, the complete graph is forced. For $n=k+2$, an
extremal graph has minimum degree at least $n-2$ and
$\ceil{(n-2)n/2}$ edges by the minimum-size theorem. Its complement
is therefore a maximum matching in $K_n$, unique.

For $n=k+3\ge8$, the complements of $C_n$ and $C_3\cup C_{n-3}$
are $(n-3)$-regular, $(n-3)$-connected and edge-pancyclic by
Lemma~\ref{lem:uniq-dense-complements}. The graphs $C_n$ and
$C_3\cup C_{n-3}$ have one and two components, respectively, so
their complements are nonisomorphic.

Let $n=k+4$. At $n=9$, the size witness is $C_9^2$ with
$\{04,05,16,27,38\}$ added, after rotating the labels so that
the vertex of degree six is $0$. For a second example add
$\{03,05,16,28,47\}$ to $C_9^2$. It has the same degrees,
and all added edges have cyclic distance at most four, so
Lemma~\ref{lem:cycle-power} gives edge-pancyclicity. Its
complement has the following neighborhoods, where $abc$
denotes $\{a,b,c\}$.
$$
\begin{array}{c|ccccccccc}
v&0&1&2&3&4&5&6&7&8\\ \hline
N_{\overline G}(v)&46&457&567&678&018&128&023&123&345
\end{array}
$$
The three-element neighborhoods are distinct, so the complement
contains no $K_{2,3}$. Hence the graph is $5$-connected by
Lemma~\ref{lem:uniq-dense-complements}. The displayed
neighborhoods are independent in the complement, whereas the
complement of the size witness contains the triangle $0360$.

For even $t\ge6$ let $B_t$ be the graph consisting of two disjoint
cycles of length $t/2$ joined by a matching between corresponding
vertices. No two vertices have the same neighborhood. Vertices on
the same cycle have distinct neighbors on the other cycle, and
vertices on different cycles have different numbers of neighbors
on each cycle. For odd $t\ge7$, form $B_t$ from $B_{t-1}$ by
subdividing a matching edge. Its endpoints had no common neighbor, so
the subdivision cannot create a $K_{2,3}$ using the new vertex.
Thus each $B_t$ is connected and has no $K_{2,3}$. All its vertices
have degree three except for the subdivision vertex at odd order.

For $n\ge11$, take the complements of $B_n$ and $K_4\cup B_{n-4}$.
By Lemma~\ref{lem:uniq-dense-complements}, both graphs are
$(n-4)$-connected and edge-pancyclic. Their degrees give equality
in the degree bound, and their complements have different numbers
of components.

At $n=10$, the complement of the size witness $C_{10}^3$ is
$B_{10}$. The edges of cyclic distance four form two $5$-cycles,
and the antipodal matching joins corresponding vertices. For the
second graph, use $\overline K_4\vee C_6$, where the join adds all
edges between the two graphs. It is $6$-regular and its complement is
$K_4\cup B_6$, since $\overline{C_6}$ consists of two triangles
joined by the antipodal matching. Thus the join is $6$-connected
and its complement has two components. To obtain cycles of lengths three through seven in
the join, close a path of the appropriate length in $C_6$ through
one vertex of the independent set. The path can contain a
prescribed cycle edge or start at the cycle end of a prescribed
cross edge. For lengths eight through ten, insert two, three or
four independent vertices into distinct edges of $C_6$, preserving
a prescribed cycle edge or creating a prescribed cross edge.
\hfill$\Box$

\subsubsection{Connectivity at least $6$ at larger orders}

Let $r\ge1$ and $n\ge2r+3$ be integers. Define $D(n,r)$
to be the graph with vertex set $\{0,1,\ldots,n-1\}$ in which
two distinct vertices $i,j$ are adjacent if and only if
$$
j-i\equiv a \text{ or }-a\pmod n
\quad\text{for some }a\in\{1,\ldots,r+1\}\setminus\{r\}.
$$
Since $n\ge2r+3$, these steps give each vertex exactly $2r$
distinct neighbors. Thus $D(n,r)$ is $2r$-regular.

\begin{lemma}\label{lem:d-super}
If $r\ge3$ and $n\ge2r+5$, then $D(n,r)$ is $2r$-connected.
\end{lemma}

{\bf Proof.}
Let $S\subseteq V(D(n,r))$ with $|S|\le2r-1$. At least
$n-(2r-1)\ge6$ vertices survive. List them in cyclic order on $C_n$.
The length of the gap between consecutive survivors in this order is
the number of deleted vertices strictly between them on the corresponding
arc of $C_n$. If the gap has length at most $r-2$, its endpoints are
adjacent in $C_n^{r-1}$, a spanning subgraph of $D(n,r)$. If at most
one gap has length at least $r-1$, these adjacencies connect all the
survivors in cyclic order, omitting that one gap if it exists.

Suppose now that at least two gaps have length at least $r-1$.
There are exactly two, since $3(r-1)>2r-1$ for $r\ge3$.
They divide the surviving vertices into two nonempty sets, each
connected by the preceding adjacencies. If one gap has length $r$,
the edge of step $r+1$ between its endpoints joins the two sets.
No gap can be longer, since the other contains at least $r-1$ deletions.

It remains to consider two gaps of length $r-1$. At most one vertex
outside these gaps is deleted. One of the two intervening arcs contains
at least three survivors. At one end of that arc, the immediate neighbor
of its endpoint toward the interior also survives. Otherwise the two
positions immediately inside its ends would be distinct deleted vertices.
From this neighbor to the first survivor across the adjacent gap there
are exactly $1+(r-1)+1=r+1$ steps on $C_n$. The edge of step $r+1$
therefore joins the two sets. Thus $D(n,r)-S$ is connected in every case.
\hfill$\Box$

\paragraph{Even connectivity}

\begin{lemma}\label{lem:uniq-even-switch}
For $r\ge3$ and $n\ge2r+5$, the graphs $P(n,r)$ and $D(n,r)$
are nonisomorphic, $2r$-connected and edge-pancyclic.
\end{lemma}

{\bf Proof.}
Connectivity follows from Lemmas~\ref{lem:cycle-power} and
\ref{lem:d-super}. Both graphs contain $P(n,r-1)$, and every
edge has cyclic distance at most $r+1\le2(r-1)$.
Lemma~\ref{lem:cycle-power} supplies paths of all lengths from
two to $n-1$ between the endpoints of each edge. Closing the paths with
that edge gives all cycle lengths.

In $P(n,r)$ an edge of step one has $2r-2$ common neighbors.
Let $c=n-2r-1\ge4$. Translating the neighborhood of $0$ in the
complement of $D(n,r)$ by $-r$ gives
$$
E=\{0\}\cup[2,c-1]\cup\{c+1\},
$$
where the interval contains integers. An edge of step $a$ in $D(n,r)$
therefore has $2r-c-1+|E\cap(E+a)|$ common neighbors.
There is no wraparound in $E+a$ since $c+1+a<n$.
For $a\ge4$, the intersection lies in $[a,c+1]$ and has size
at most $c-2$. For $a=1,2,3$, the positions of $[a,c+1]$ excluded from the
intersection include, respectively, $1,2,c,c+1$, or $3,c$, or $c$.
Thus $|E\cap(E+a)|\le c-2$ in all cases. Every edge of $D(n,r)$
has at most $2r-3$ common neighbors, proving nonisomorphism.
\hfill$\Box$

\paragraph{Odd connectivity and nearby orders}

\begin{proposition}\label{prop:odd-connectivity-near}
Let $r\ge3$, $n\ge2r+6$ and $\lfloor n/2\rfloor\le2r$. There
are two nonisomorphic edge-pancyclic $(2r+1)$-connected graphs
of order $n$ and size $\ceil{(2r+1)n/2}$.
\end{proposition}

{\bf Proof.}
Let $m=\lfloor n/2\rfloor$, $h=m-r\ge3$ and $t=h-1$. The size
witness in Proposition~\ref{prop:high-size} uses edges of cyclic
distance $m$ added to $P(n,r)$. Replace the edges $0m$ and
$t(m+t)$ by $0(m+t)$ and $tm$. These new edges have cyclic
distances $r+1$ or $r+2$. The degrees are preserved, and
Lemma~\ref{lem:cycle-power} gives edge-pancyclicity.
The four switched endpoints are pairwise nonconsecutive.
A shorter surviving interval of size at least two in a
possible two-gap cut thus has a vertex whose edge of distance
$m$ is unchanged. By the interval calculation in the proof of
Lemma~\ref{lem:matching-on-power}(1), this edge reaches the other interval. A singleton has a surviving
added neighbor because all added edges are base non-edges.
This proves connectivity.

We distinguish the graphs by the number of edges with at
least $2r-1$ common neighbors. For a base edge of cyclic
distance $a\le r$, the base common-neighbor count is
$$
2r-a-1+\max\{0,2r-n+a+1\},
$$
counting along the two arcs between its endpoints. The maximum
term is at most $\max\{0,a-2h+1\}$.
When $n$ is odd, the original graph has just one triangle
using two added edges, namely $0,m,2m,0$. Thus the base edge
$0(2m)$ has $2r-1$ common neighbors. For all other base edges,
the common neighbors contributed by added edges each use
one added edge and one base edge. For $a<h$, there are no such
neighbors because $m>a+r$. For $a=h$, there are at most two.
Indeed, only the vertex $m$ at odd order has two added neighbors,
$0$ and $2m$. Just one of them is within distance $r$ of a
vertex at distance $h$ from $m$. For $a>h$, there are at most
three additional common neighbors. These bounds give at most
$2r-2$ in each case, using $h\ge3$. An added edge has at most
$2(2r-m+1)$ base common neighbors and gains at most one from
a triangle with two added edges, giving at most $2r-3$.

After the switch, each of $t(t+1)$ and $(m-1)m$ has its
$2r-2$ base common neighbors and one more because of the new
edge $tm$. The original graph has at most one edge above
the threshold $2r-2$, whereas the switched graph has at least
two. This proves nonisomorphism.
\hfill$\Box$

\paragraph{Odd connectivity and larger orders}

\begin{proposition}\label{prop:odd-connectivity-far}
Let $r\ge3$ and $\lfloor n/2\rfloor>2r$. There are two
nonisomorphic edge-pancyclic $(2r+1)$-connected graphs of order
$n$ and size $\ceil{(2r+1)n/2}$.
\end{proposition}

{\bf Proof.}
Take the size witness from Proposition~\ref{prop:high-size},
with $L$ the smallest odd integer greater than $r+1$.
Make the following switch, lengthening both edges from $L$ to
$L+1$.
$$
\begin{array}{c|c|c}
 &\text{edges removed}&\text{edges added}\\ \hline
n\text{ even}&0L,\ (L+1)(2L+1)&0(L+1),\ L(2L+1)\\
n\text{ odd}&1(L+1),\ (L+2)(2L+2)&1(L+2),\ (L+1)(2L+2)
\end{array}
$$
The degrees are preserved and every added edge still has cyclic
distance at most $2r$. Hence the new graph is edge-pancyclic by
Lemma~\ref{lem:cycle-power}.

For connectivity, take relative coordinates $[0,a-1]$ and
$[a+r,n-r-1]$ for the intervals in a possible two-gap cut,
where $a+r\le\lfloor n/2\rfloor$. All added edges have cyclic
distance at least $r+2$, so if $a\le2$ any added edge at a vertex
of the shorter interval reaches the other interval. Now suppose
$a\ge3$. For an added edge $ij$, let $d=\dist_{C_n}(i,j)$. At $i$ the
edge points forward if $j\equiv i+d\pmod n$, and backward if
$j\equiv i-d\pmod n$. Since $d\le 2r<\lfloor n/2\rfloor$, exactly
one of these alternatives holds. In either size witness, no two
consecutive vertices have only forward added edges. The switch creates
just one such pair, with original labels $L-1,L$ at even order
and $L,L+1$ at odd order. The vertex following this pair has a
backward edge of length $L+1$. Thus among the first three vertices
of the shorter interval there is a backward edge at position
$h\le1$, or one of length $L+1$ at $h=2$. For its length $d$,
we have $a+r\le n-d+h\le n-r-1$. This rules out the cut.

For an edge at cyclic distance $d\in\{L,L+1\}$ the base
common-neighbor count is $2r-d+1$, since $n>4r$ excludes
common neighbors on the longer arc. The switch therefore
reduces the number of triangles using exactly one added edge
by two. At even order there is no triangle using two added
edges. At odd order the only two added edges sharing a vertex
join $n-L-1$ to $0$ and $n-1$. Neither participates in the switch,
so the triangle they form with $0(n-1)$ persists. The graphs have different triangle counts.
\hfill$\Box$

Propositions~\ref{prop:odd-connectivity-near}
and~\ref{prop:odd-connectivity-far} cover all $k=2r+1\ge7$ and
$n\ge k+5$.

This proves Theorem~\ref{thm:edge-unique}. \hfill$\Box$

\section{Minimum size under the vertex condition}\label{sec:vertex-size-main}

\begin{theorem}\label{thm:vertex-minimum}
Let $k,n,s$ be integers with $1\le k\le n-1$ and $3\le s\le n$, and let $g(k,n,s)$ be
the minimum size of a $k$-connected graph of order $n$ in which every vertex lies in an $s$-cycle.
Then
$$
g(k,n,s)=
\begin{cases}
\displaystyle n-1+\left\lceil\frac ns\right\rceil,
&k=1,\\[7pt]
\displaystyle n-1+\min\left\{
\left\lceil\frac{n-2}{s-2}\right\rceil,\,
1+\left\lceil\frac ns\right\rceil\right\},
&k=2,\\[7pt]
\displaystyle (3n/2)+1,
&k=s=3,\ n>4\text{ even},\ 6\nmid n,\\[5pt]
\displaystyle \left\lceil kn/2\right\rceil,
&\text{otherwise}.
\end{cases}
$$
\end{theorem}

In this section an admissible graph satisfies the vertex condition, and an
extremal graph attains $g(k,n,s)$.

\begin{theorem}\label{thm:vertex-unique}
Let $k,n,s$ and $g(k,n,s)$ be defined as in Theorem~\ref{thm:vertex-minimum}. Then there is a unique
graph attaining $g(k,n,s)$ if and only if one of the following conditions holds:
\begin{enumerate}
\item $k=1$ and $n\le2s$;
\item $k=2$ and either $n\le2s-2$, or
      $s=3$, $n\ge6$, and $n\equiv0$ or $2\pmod3$;
\item $k=s=3$ and $n\in\{4,5,6,7,9,11,12,13\}$;
\item $k=3$, $s\ge4$, and either $n\in\{4,5\}$ or $(n,s)=(6,5)$;
\item $k\ge4$ and either $n\le k+2$ or $(k,n)=(4,7)$.
\end{enumerate}
\end{theorem}

\begin{figure}[h]
\centering
\includegraphics[width=0.32\textwidth]{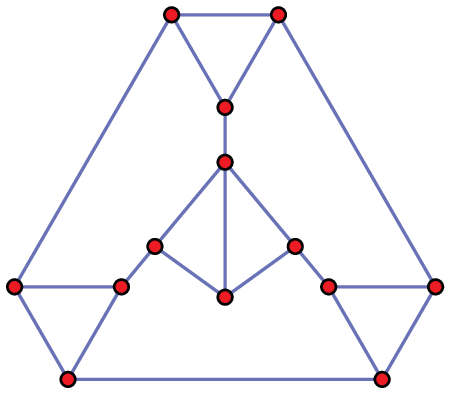}
\caption{The graph $H(3,13,3)$}
\label{fig:vertex-extremal-example}
\end{figure}

\Needspace{15\baselineskip}
Let $H(k,n,s)$ be the unique extremal graph in Theorem 4. The graph $H(3,13,3)$ is depicted in Figure~\ref{fig:vertex-extremal-example}.

Section~\ref{sec:vertex-size} proves the minimum-size formula by
establishing the lower bounds and constructing graphs that attain them.
Section~\ref{sec:vertex-unique} uses that formula to classify the
equality cases and gives a comparison graph wherever needed.

\subsection{Connectivity-preserving operations and cubic examples}

For $k\ge3$, the degree bound gives
$$
e(G)\ge\left\lceil\frac{kn}{2}\right\rceil.
$$

\begin{lemma}\label{lem:operations}
The following operations preserve $3$-connectivity:
\begin{enumerate}
\item subdivide an edge $ab$ by a new vertex $w$ and add $wz$,
where $z$ is an old vertex distinct from $a,b$;
\item replace a degree-three vertex by a triangle, attaching its
three former neighbors to distinct vertices of the triangle.
\end{enumerate}
They increase the order and size by $(1,2)$ and $(2,3)$, respectively.
\end{lemma}

{\bf Proof.}
In (1), if $w$ survives at most two deletions, replace each use of
$ab$ by $awb$ in the surviving old graph. At least one neighbor of
$w$ survives. If $w$ is deleted, the old graph with at most one
vertex deleted is $2$-connected, so removing $ab$ leaves it connected.

In (2), if the triangle survives intact, contract it and use the
old connectivity. If it loses one vertex, at most one old vertex
is deleted, and at least one of the two remaining attachments survives.
If it loses two vertices, the last attachment survives. In both cases
the surviving old vertices are connected by $3$-connectivity of the
old graph after deleting the vertex that was replaced and any other
deleted old vertex. The changes in order and size follow by counting.
\hfill$\Box$

\begin{lemma}\label{lem:prisms}
For $h\ge3$, let $P_h=C_h\square K_2$ be the prism, and let
$M_{2h}$ be the cycle $C_{2h}$ with its antipodal matching added.
Both graphs are cubic and $3$-connected, and exactly one is
bipartite. For $h\ge4$, both are triangle-free and contain no
$K_{2,3}$ as a subgraph.
\end{lemma}

{\bf Proof.}
In the prism, if two deletions occur in one layer, the intact layer
joins all survivors by the spokes. If each layer loses a vertex, the
two remaining paths have a surviving spoke between them. In the
M\"obius ladder, label two deleted vertices $0,d$ with $1\le d\le h$.
If $d=1$, the remaining ring is a path. If $d>1$, the antipodal
edge $1(h+1)$ joins the two paths. The prism is bipartite exactly
when $h$ is even, and the ladder exactly when $h$ is odd.

For $h\ge4$, neither graph has a triangle. In a cubic graph a
$K_{2,3}$ would require two vertices with the same neighborhood.
In the prism, different vertices in one layer have distinct
neighbors in the other layer, and vertices in different layers have
different numbers of neighbors
in each layer. In the ladder, the neighborhood $\{i-1,i+1,i+h\}$
of $i$ determines $i$ as the middle of the unique two-edge ring
path joining two vertices in that set. \hfill$\Box$

\subsection{Proof of the minimum-size theorem}\label{sec:vertex-size}

Let $G$ be any admissible $k$-connected graph of order $n$.
We give an explicit lower bound on $e(G)$ in each case and
then construct a graph attaining it.

\subsubsection{Connectivity $1$ and $2$}\label{sec:vertex-low-size}

The \emph{cycle rank} of a graph $F$, denoted by $\rho(F)$, is
$$
\rho(F)=e(F)-|F|+c(F),
$$
where $c(F)$ is the number of components of $F$. In particular, if
$G$ is connected and has order $n$, then
$$
r=\rho(G)=e(G)-n+1.
$$
Set
$$
t=\left\lceil\frac ns\right\rceil,\qquad
q=\left\lceil\frac{n-2}{s-2}\right\rceil.
$$

\begin{lemma}\label{lem:lower}
An inclusion-minimal cover of the vertices of a connected graph $G$
by $p$ $s$-cycles satisfies $t\le p\le r$. If $G$ is $2$-connected
and $p=r$, then $n\le(s-2)r+2$.
\end{lemma}

{\bf Proof.}
Each selected cycle has a vertex in no other selected cycle, and
therefore an edge in no other selected cycle. Lemma~\ref{lem:short-cover}
gives $p\le r$ and the bound when $G$ is $2$-connected and $p=r$.
Counting vertices in the cover gives $n\le sp$, so $t\le p$.
\hfill$\Box$

For the constructions, let $d=ts-n$. Start with $t$ disjoint
$s$-cycles. If $d>0$, identify a path on $d$ vertices in two
of them, which is possible since $1\le d\le s-1$. Denote the
union of these two cycles by $B$. Let $H$ be the union of all
$t$ cycles after any identifications. If $d=0$, the components
of $H$ are the $t$ disjoint $s$-cycles. If $d>0$, they are $B$
and the remaining $t-2$ cycles. In particular, when $d=1$ the
two cycles in $B$ meet at a cut vertex of $B$. In all cases
$H$ has order $n$ and cycle rank $t$.

\paragraph{Connectivity $1$}

Lemma~\ref{lem:lower} gives $r\ge t$, and therefore
$$
e(G)\ge n-1+\ceil{\frac ns}.
$$
Order the components of $H$, placing $B$ first if it occurs.
Join consecutive components by a single cut edge. In each intermediate
cycle choose distinct endpoints for its two incident cut edges.
If a cut edge is incident with $B$, choose its endpoint in $B$
outside the common path of the two cycles. The resulting graph
has cycle rank $t$ and the original $s$-cycles cover its vertices.

\paragraph{Connectivity $2$}\label{sec:vertex-two-connected}

The lemma gives $r\ge q$ when $p=r$, and $r\ge t+1$ when $p<r$.
Thus $r\ge\min\{q,t+1\}$, and hence
$$
e(G)\ge n-1+\min\left\{
\ceil{\frac{n-2}{s-2}},\,1+\ceil{\frac ns}\right\}.
$$
If $n=s$, the cycle $C_s$ attains the bound. Suppose $n>s$.

If $q\le t+1$ and either $s\ge4$ or $n\le5$, the ceiling
$1+\ceil{n/(s-1)}$ is at least $1+t\ge q$. Thus the theta
construction in Section~\ref{sec:edge-size-low} attains the
required bound while satisfying the stronger edge condition.

In the remaining cases $q\ge t+1$, using $q=n-2\ge t+1$
when $s=3$ and $n\ge6$. The graph $H$ has at least two components. Indeed,
if $t=2$ and $s\ge4$, then $n\le2s$ gives $q\le3=t+1$.
If $t=2$ and $s=3$, the only case in this branch is $n=6$,
with $d=0$. List the components of $H$ in cyclic order as
$H_1,\ldots,H_c$. Choose two distinct vertices $u_i,v_i$ of $H_i$.
In $B$, if it occurs, choose one vertex from each cycle outside
their common path. Add the edges $v_i u_{i+1}$ for $1\le i\le c$,
where $u_{c+1}=u_1$. These edges join the components and increase
the cycle rank by one. Deleting any vertex removes at most one
of the new edges. Each $H_i$ remains connected after the deletion,
except when $d=1$ and the deleted vertex is the common vertex of
the two cycles in $B$. In that case the two surviving paths in $B$
are joined through the other components by the new edges.
Thus the resulting graph is $2$-connected, and its original
cycles cover all vertices.

\subsubsection{Connectivity $3$}

\paragraph{Triangles}\label{sec:triangles}

The degree bound gives
$$
e(G)\ge\ceil{3n/2}.
$$
In a cubic graph, intersecting triangles share an edge. If two
triangles share an edge $uv$ and have third vertices $a,b$, deleting
$a,b$ separates $u,v$ from every other surviving vertex. Thus a cubic
$3$-connected graph with triangle coverage is $K_4$ or has a partition
into triangles. The partition gives $3\mid n$ and cubicity gives
$2\mid n$. For even
$n>4$ with $6\nmid n$, equality in the degree bound is
impossible. Since $e(G)$ is an integer, we obtain the stronger bound
$$
e(G)\ge\frac{3n}{2}+1.
$$

For $n=4,6$, use $K_4$ and the triangular prism, respectively. At
$n=12$, expand each vertex of $K_4$ into a triangle by
Lemma~\ref{lem:operations}. For $n=6p$ with $p\ge3$, expand every vertex
of $P_p$ in the same way. These cubic $3$-connected graphs have a
partition into triangles.

For the remaining even orders, start with the graph of order $6h$
just constructed, where $h\ge1$, and choose a triangle $uva$ in its
partition. Subdivide $uv$ by $w$ and join $w$ to $a$. Then subdivide
$uw$ by $z$ and join $z$ to $a$. The triangles $auz,azw,awv$ cover
$a,u,v,w,z$. Only $a$ has degree five, and the other vertices are
cubic. This attains $3n/2+1$ at $n=6h+2$. Expanding $u$ into a triangle
leaves $a,v,w,z$ covered by $azw$ and $awv$, and attains
the same bound at $n=6h+4$.

At order five, use the wheel on a $4$-cycle, whose center and rim
edges give covering triangles. After at most two deletions the
surviving center connects the rim, or the rim loses at most one
vertex. At order seven, subdivide an edge of a
triangle in the triangular prism and join the subdivision vertex to
the third vertex. The vertices of the original triangle together
with the subdivision vertex induce a diamond. Expanding a tip of the diamond
yields an example of order nine, because the other
three vertices of the diamond still form a triangle. For order eleven,
start with the prism on triangles $xuv,abc$ and matching $xa,ub,vc$.
Expand $b,c$ into triangles, subdivide the edge from $a$ to the
expanded $b$ by $w$, and add $wx$. The triangles $xuv,xaw$ and the two
expanded triangles cover all vertices. Lemma~\ref{lem:operations}
gives $3$-connectivity of these constructions. Each graph has one
degree-four vertex and all others cubic, so attains the degree bound.

Each example of order seven, nine or eleven has a triangle consisting
of cubic vertices and disjoint from the rest of the selected triangle
cover. Expanding its three vertices into triangles adds six vertices
and preserves coverage and the degree pattern. The three new triangles
can be used to repeat the operation. Thus the degree bound is attained
at every odd order.

\paragraph{Cycle lengths at least four}\label{sec:cubic-long}

Every admissible $3$-connected graph $G$ satisfies
$$
e(G)\ge\ceil{3n/2}.
$$
Theorem~\ref{thm:edge-minimum} gives a graph of size $\lceil3n/2\rceil$
with every edge in an $s$-cycle, except possibly when $s=4$ and
$n$ is odd with $n\ge9$. For this last case we give a construction
that also supplies the two comparison graphs for odd orders in
the uniqueness proof.

Let $n=2m+1$ with $m\ge3$. In the prism $P_m$, write its two
layers as $u_0,\ldots,u_{m-1}$ and $v_0,\ldots,v_{m-1}$ in cyclic
order, with spokes $u_iv_i$. In each of two copies of the prism
subdivide $v_0v_1$ by $w$. Add $wu_1$ in the first copy and
$wu_2$ in the second. Lemma~\ref{lem:operations} gives
$3$-connectivity, and each resulting graph has $3m+2$ edges.
The original prism squares other than $u_0u_1v_1v_0u_0$
cover all old vertices. The $4$-cycles $wv_0u_0u_1w$
and $wv_1u_1u_2w$ cover $w$ in the respective graphs.
The unique vertex of degree four lies in one more triangle in
the first graph. In both graphs its two neighbors in the outer
cycle are adjacent exactly when $m=3$. The first graph has
the additional triangle $u_1v_1wu_1$.

\medskip
The following construction gives vertex coverage for two specified
cycle lengths in the same cubic graph.

\begin{lemma}\label{lem:two-lengths}
Let $m\ge3$ and $1\le j<m$, with indices modulo $m$.
Let $F$ be a graph with vertex set $\{0,1,\ldots,m-1\}$
such that every component of $F$ is a path with at least one
edge and
$$
E(F)\subseteq\{i(i+j):0\le i<m\},
$$
where vertex labels are read modulo $m$.
Let $H$ be a cycle such that $F$ is a spanning subgraph of $H$.
Take the copy of $H$ on $\{v_0,\ldots,v_{m-1}\}$ under the map
$i\mapsto v_i$, so the inner edge corresponding to $ij\in E(H)$ is
$v_iv_j$. Form $G(H)$ from this inner cycle, the disjoint outer cycle
$u_0u_1\cdots u_{m-1}u_0$, and the spokes $u_iv_i$.
Then $G(H)$ is cubic and $3$-connected. Its vertices are covered by
$(j+3)$-cycles, each using exactly one inner edge, which corresponds
to an edge of $F$. Its vertices are also covered by $(m+j+1)$-cycles,
each containing the inner copy of every edge in $E(H)\setminus E(F)$.
\end{lemma}

{\bf Proof.}
If two deletions occur in one layer, the intact layer joins all
survivors by the spokes. If each layer loses a vertex, their
surviving paths share at least one index and hence are joined.
For each edge $a(a+j)$ of $F$, take the forward outer path from
$u_a$ to $u_{a+j}$ together with its endpoint spokes. Close the
resulting path either with the inner edge $v_av_{a+j}$ or with the
$(v_a,v_{a+j})$-path obtained by deleting that edge from the inner
cycle. The two cycles have lengths $j+3$ and $m+j+1$, respectively.
Both families cover all vertices because every index is incident
with an edge of $F$. In the second family the inner path contains the
copy of every edge of $H$ except $a(a+j)$, so it contains the copy
of every edge in $E(H)\setminus E(F)$. \hfill$\Box$

We choose $F,H$ as follows. Write $h=\min\{j,m-j\}$ and
$g=\gcd(m,h)$. The graph with edges $i(i+h)$ is a union of
cycles, or a matching if $2h=m$. If $g=1$, take it as $H$
and omit one edge to obtain $F$. If $g>1$, in each residue
class $i$ modulo $g$ remove the edge $i(i+h)$ from its cycle,
or retain that edge if the component is a matching edge.
The resulting paths have endpoints $L_i=i$ and $R_i=i+h$, for
$0\le i<g$. Form $H$ by adding the connectors $R_iL_{i+1}$,
where the subscripts of the paths are read modulo $g$.

\subsubsection{Connectivity at least $4$}\label{sec:vertex-high-size}

Every admissible graph $G$ satisfies
$$
e(G)\ge\ceil{kn/2}.
$$
For $k\ge4$, Theorem~\ref{thm:edge-minimum} supplies a $k$-connected graph
of size $\lceil kn/2\rceil$ with every edge in an $s$-cycle.
Every vertex is incident with an edge, so this construction
attains the degree bound for vertex coverage.

This proves Theorem~\ref{thm:vertex-minimum}. \hfill$\Box$

\subsection{Proof of the uniqueness theorem}\label{sec:vertex-unique}

We use Theorem~\ref{thm:vertex-minimum} to determine the equality cases.
In each nonunique case we exhibit two nonisomorphic extremal graphs.

\subsubsection{Connectivity $1$ and $2$}

Use $t,q,d$ and the constructions of
Section~\ref{sec:vertex-low-size}. First consider a connected
admissible graph of cycle rank at most two. Every vertex has degree at
least two, so cycle rank one gives $C_s$. At cycle rank two, the degree sum gives one vertex of degree four or
two vertices of degree three. Suppressing the degree-two vertices leaves two loops at one vertex, two loops
joined by an edge, or three parallel edges. In the first two cases,
before suppression the graph consists of two cycles sharing one vertex
or of two vertex-disjoint cycles joined by a path, respectively.
The vertex condition forces both cycles to have length $s$. In the
second case the joining path has length one, since an internal vertex
of this path would lie on no cycle. The orders in the first two cases
are therefore $2s-1$ and $2s$, respectively.

In the third case the graph is a theta graph. For $n>s$, two
$s$-cycles are needed to cover its vertices. Their common path
has length $2s-n-1$ and the other two paths have length $n-s+1$,
as follows by adding the path lengths. These lengths determine
the graph for $s<n\le2s-2$, the precise range in which the lengths
give a simple theta graph.

\paragraph{Connectivity $1$}

The preceding cycle-rank-one and cycle-rank-two cases give uniqueness for
$t\le2$. For $t\ge3$, let $H$ again denote the union of the
chosen $s$-cycles in the construction of Section~\ref{sec:vertex-low-size}.
Index its components so that $B$ comes first when $d>0$. Compare
the chain obtained above with the graph obtained by fixing a vertex of
maximum degree in the first component and joining it by a cut edge
to one vertex of each other component. When $d=0$, the maximum
degrees are three and $t+1$. When $d>0$, they are $\Delta(B)$
and $\Delta(B)+t-2$. Thus uniqueness holds exactly for $n\le2s$.

\paragraph{Connectivity $2$}

When $n=s$ the extremal graph is $C_s$. When $s<n\le2s-2$ it
has cycle rank two and is the theta graph, the only cycle-rank-two option
that is $2$-connected. Now assume $n\ge2s-1$.

In the theta branch of the size proof, both minima are $n-1+q$.
Since $n\ge2s-1$ and the branch excludes $s=3$ with $n\ge6$,
Theorem~\ref{thm:edge-unique} gives two nonisomorphic edge-extremal
graphs. Both are also vertex-extremal.

Suppose the size proof joins the components of the union $H$ of the
chosen $s$-cycles in cyclic order. If $s\ge4$, then $t\ge3$,
so some component of $H$ is an $s$-cycle. Choose the endpoints
of its two incident joining edges at distance one or two on that cycle. The first
choice has one more edge whose two endpoints have degree at least
three, since only the two chosen vertices have such degrees on that
cycle. If $s=3$ and $d=2$, then $B$ is a diamond. Since $B$ is
$2$-connected, any two distinct vertices of $B$ can serve as
endpoints of the joining edges. Choosing the two degree-two
vertices or the two degree-three vertices gives maximum degree
three or four, respectively.

It remains to consider $s=3$ and $d\in\{0,1\}$ in the cyclic
construction range $n\ge6$. A minimal triangle cover of an extremal
graph has $t\le p\le t+1$. Equality $p=r=t+1$ would give
$n\le t+3$ by Lemma~\ref{lem:lower}, which is impossible.
Thus $p=t$. The cover consists of disjoint triangles if $d=0$,
and of two triangles sharing one vertex together with disjoint
triangles if $d=1$. Let $H$ be their union and let $H_1,\ldots,H_c$
be its components. Here $c=t$ if $d=0$ and $c=t-1$ if $d=1$, so
$c\ge2$. Since $H$ spans $G$, $\rho(H)=t$, and $\rho(G)=t+1$, we have
$$
 |E(G)\setminus E(H)|=e(G)-e(H)=(n+t)-(n-c+t)=c.
$$
For $1\le i\le c$, let $\delta_i$ be the set of edges of $G$ with
exactly one endpoint in $V(H_i)$. Since $G$ is $2$-connected,
$|\delta_i|\ge2$ for every $i$. Each edge joining two distinct
components of $H$ is counted twice in the sum below, and an edge with
both endpoints in one component contributes zero. Hence
$$
 2c\le\sum_{i=1}^c|\delta_i|\le 2|E(G)\setminus E(H)|=2c.
$$
Equality gives $|\delta_i|=2$ for every $i$ and shows that every edge
outside $H$ joins two distinct components. Contract each component of
$H$ to a single vertex, keeping all edges between different components.
The resulting multigraph is connected and $2$-regular, with $c$ vertices
and $c$ edges. For $c\ge3$ it is a cycle of length $c$. For $c=2$ it
consists of two vertices joined by two parallel edges.

The attachments in each triangle
component are distinct by $2$-connectivity. In the component
of two intersecting triangles they are in different triangles
and avoid the shared vertex, since otherwise that vertex
would be a cut vertex. The symmetries of each component now
determine the graph.

This gives precisely the additional unique cases $s=3$,
$n\ge6$, and $n\equiv0$ or $2\pmod3$.

\subsubsection{Connectivity $3$}

\paragraph{Triangles}

For $n=4$ the graph is $K_4$. Let $H$ be the spanning subgraph of
$G$ whose edges are precisely the edges of $G$ that lie on triangles.
Contract each component of $H$ to a vertex, delete the resulting loops,
and retain parallel edges. Call the resulting multigraph the \emph{core}.
If $6\mid n$, an extremal graph is cubic and the argument in
Section~\ref{sec:triangles} shows that the components of $H$ are
triangles. A cut of at most two edges in the core would lift to a
cut between unions of these triangles. Deleting its endpoints on
one side would separate the two sides, since each triangle has
three vertices. Thus the core
has no edge cut of size less than three. In a cubic core of order
greater than two, parallel edges are impossible, since their two
endpoints would have an edge boundary of size at most two.

At orders six and twelve, the cubic core is the triple edge or $K_4$,
respectively. The three incident edges can be assigned to the vertices
of a triangle in any order, giving a unique expansion in each case.
For $n=6p$ with $p\ge3$, expand every vertex of $M_{2p}$ into a triangle
to obtain a second extremal. Contraction recovers the distinct cores
$P_p$ and $M_{2p}$ of the two examples.

At odd order there is one degree-four vertex $x$, with all other
vertices cubic. At order five the complement is a two-edge matching
and an isolated vertex, giving the wheel. Suppose $n>5$. No two
triangles can share an edge with cubic endpoints by the deletion argument
in Section~\ref{sec:triangles}. The graph induced by $N(x)$ has
maximum degree two and at least one edge. A triangle there would make
$x$ a cut vertex. A $4$-cycle would exhaust the degrees of $x$ and
its neighbors. A three-edge path is also impossible, since deleting
its endpoints separates $x$ and its two internal vertices from the
rest. Thus the union $J$ of the triangles through $x$ is one of
the three subgraphs in the table. For each edge of $G$ with
exactly one endpoint in $J$, we call that endpoint a \emph{port}
of $J$. A vertex is listed once for each such incident edge.
$$
\begin{array}{c|c|c}
J&\text{order of }J&\text{ports of }J\\ \hline
\text{triangle }xyz&3&x,x,y,z\\
\text{diamond with centers }x,y\text{ and tips }u,v&4&x,u,v\\
\text{two triangles }xab,\ xde&5&a,b,d,e
\end{array}
$$
Any triangle avoiding $x$ that meets $J$ would share an edge with
cubic endpoints with one of the triangles through $x$. Thus $J$
is the component of $H$ containing $x$, and every other component
of $H$ is a triangle. The residue of $n$ modulo three determines
which of the three subgraphs occurs as $J$. Since each component
of $H$ has at least three vertices, the same cut argument applies
to the core.

For $n=7,13$ the subgraph $J$ is a diamond and the cubic core is the triple
edge or $K_4$. The symmetries of the core and of the ordinary
triangles give a unique attachment of the diamond ports. For $n=9,11$,
the core has a degree-four vertex $r$ and two cubic vertices $A,B$.
The degrees force two edges from $r$ to each of $A,B$ and one edge
$AB$. At order nine, the two ports at $x$ must go to different
ordinary triangles. At order eleven, the two ports in each triangle
through $x$ must also go to different ordinary triangles. In either
case, if the two ports go to the same triangle, deleting $x$ and
the endpoint of $AB$ in that triangle disconnects the graph.
The symmetries of $J$, of the two triangles, and of the core
identify all admissible assignments in each case.

For $n=6p+1\ge19$, use the two graphs of order $6p$ with cores $P_p$
and $M_{2p}$. Replace one triangle of each by a diamond as in the
order-seven construction. Contracting the components of the union
of all triangles in each graph recovers the two distinct cores.

For $n=15+6t$ and $n=17+6t$, start with the wheel of order five
with center $c$ and cyclic rim $a,b,d,e$. Expand $e$, then its new
neighbor of $c$, for a total of $t$ expansions. Only $c$ has degree
four. For $t>0$, $N(c)$ induces the path $abd$ and an isolated
vertex $q$. For $t=0$, write $q=e$.

Now expand all vertices other than $c$ into triangles. At $n=15+6t$,
replace $c$ by a triangle whose ports have multiplicities $(2,1,1)$.
Assign the two ports at its degree-four vertex to $a,b$ in one
graph and to $a,d$ in the other. At $n=17+6t$, replace $c$ by two
triangles sharing one vertex, assigning their port pairs to
$\{a,b\}\mid\{d,q\}$ or to $\{a,d\}\mid\{b,q\}$. Each replacement
has four ports assigned to distinct neighbors. An intact replacement
contracts to $c$. After deleting one or two of its vertices, the
outside graph remains connected, and every surviving component of
the replacement has at least two ports or one port, respectively.
Thus every component retains an attachment and each graph is
$3$-connected. All vertices lie in triangles and
only one vertex has degree four. In both comparisons the component
of $H$ containing the degree-four vertex identifies the paired
neighbors in the core. At least one pair
is adjacent in the first graph, whereas no marked pair is adjacent
in the second.

It remains to distinguish two extremals at even orders $6h+2$ and
$6h+4$. In the order-$6h$ graph of the size proof, replace two
different triangles by diamonds using the order-seven operation.
This gives order $6h+2$, with two vertices of degree four and all
others cubic. For order $6h+4$, expand a diamond tip into a triangle,
leaving the other three vertices of that diamond in a triangle.
Both graphs attain the bounds already proved. Their maximum degree
is four, whereas the corresponding graphs of the size proof have
maximum degree five.

\paragraph{Cycle lengths at least four}

At $n=4,5$, the size and degree conditions force $K_4$ and the
wheel on a $4$-cycle, respectively. For $(n,s)=(6,5)$, the graph is
cubic and its complement is $C_6$ or $2C_3$. Of the resulting
graphs, the triangular prism and $K_{3,3}$, only the prism has
a $5$-cycle, and its $5$-cycles cover its vertices.

When $s=4$ and $n\ge7$ is odd, the two prism modifications in
Section~\ref{sec:cubic-long} attain $g(3,n,4)$ and are
nonisomorphic. In all remaining cases, Theorem~\ref{thm:edge-minimum}
gives $f(3,n,s)=g(3,n,s)$, and Theorem~\ref{thm:edge-unique}
gives two nonisomorphic edge-extremal graphs. These are also
vertex-extremal.

\subsubsection{Connectivity at least $4$}

Since $f(k,n,s)=g(k,n,s)=\lceil kn/2\rceil$ for $k\ge4$,
every pair of nonisomorphic edge-extremal graphs also witnesses
nonuniqueness for vertex coverage. At $n=k+1$, the degree condition
forces $K_n$. At $n=k+2$, the complement has maximum degree at
most one and exactly $\lfloor n/2\rfloor$ edges, so the graph is
unique. At $(k,n)=(4,7)$ the complement is $2$-regular. The only
possibilities are $C_7$ and $C_3\cup C_4$. The latter is impossible
because deleting the three vertices outside its $4$-cycle leaves
two independent edges in the original graph.

By Theorem~\ref{thm:edge-unique}, the only cases still requiring
a comparison are $k=4$, $n\ge8$, $s=3$, and $3\nmid n$. Let
$Q$ be obtained from $C_n^2$ by replacing $02,46$ by $04,26$.
This switch preserves all degrees. Of the triangles on three
consecutive cyclic vertices, only $0120$ and $4564$ disappear.
Each vertex belongs to three of these triangles in $C_n^2$,
so every vertex of $Q$ lies in a triangle.

To check $4$-connectivity, delete at most three vertices and
consider gaps between consecutive survivors in cyclic order.
A gap whose endpoints are nonadjacent in $Q$ contains at least two
deleted vertices, except for the gaps from $0$ to $2$ and
from $4$ to $6$. If a single gap has nonadjacent endpoints, the
other consecutive pairs already form a spanning path. Thus
a disconnection requires two such gaps and at least one of
the exceptions. If both gaps are exceptional, the new edge
$04$ joins the two surviving intervals. If only the gap from
$0$ to $2$ is exceptional, the other gap has two consecutive
deleted vertices on the arc from $2$ to $0$ through $4,6$.
If $4$ survives before that gap, use $04$. If $6$ survives
after it, use $26$. If neither condition holds, both $4$ and
$6$ have to belong to that gap, which is impossible. The case
in which only the gap from $4$ to $6$ is exceptional is
symmetric under $i\mapsto 6-i$ modulo $n$.

In $C_n^2$ each vertex is incident with two edges whose endpoints have
exactly two common neighbors. In $Q$ the neighbors of $0$ are
$n-2,n-1,1,4$. The edges $01$ and $0(n-2)$ have only one common
neighbor at their endpoints, namely $n-1$, and $04$ has none. Thus
$0$ is incident with at most one edge of the specified type,
which distinguishes the two graphs.

This proves Theorem~\ref{thm:vertex-unique}. \hfill$\Box$

In the formula for $g(2,n,s)$ in Theorem~\ref{thm:vertex-minimum},
the first term attains the minimum when $2n\le s^2$, and the second
attains it when $2n\ge s^2$. This follows from
$$
\frac{n-2}{s-2}-\left(1+\frac ns\right)
=\frac{2n-s^2}{s(s-2)}
$$
and the monotonicity of the ceiling function. The two terms can
agree even when $2n\ne s^2$.

\section{Comparison of the minimum sizes}\label{sec:compare-minima}

\refstepcounter{comparison}\label{rem:minima}{\bf Remark~\thecomparison.}
Let $t=\ceil{n/s}$ and $d=ts-n$, so $0\le d\le s-1$. Then
$g(k,n,s)<f(k,n,s)$ exactly for the triples in the following table.
$$
\begin{array}{c|l}
 k & \text{Condition for strict inequality}\\ \hline
 1 & d\le t-2\\
 2 & d\le \min\{t-1,\,2t-s-1\}\\
 3 & s=3\text{ and } n\ge6\\
 3 & s=4\text{ and } n\ge9\text{ is odd}
\end{array}
$$
All remaining admissible triples give equality.

{\bf Proof.}
We compare the formulas in Theorems~\ref{thm:edge-minimum} and~\ref{thm:vertex-minimum}.
For any real number $x$ and integer $b$, we have
$\ceil{x}>b$ exactly when $x>b$.

\medskip
{\bf Connectivity $1$.}
The two formulas give $g(1,n,s)=n-1+t$ and
$f(1,n,s)=n-1+\ceil{(n-1)/(s-1)}$. Therefore
$$
g(1,n,s)<f(1,n,s)
\quad\Longleftrightarrow\quad n-1>t(s-1)
\quad\Longleftrightarrow\quad d\le t-2.
$$

\medskip
{\bf Connectivity $2$.}
Let $A=\ceil{(n-2)/(s-2)}$, $B=1+t$, and
$C=1+\ceil{n/(s-1)}$. Subtracting $n-1$ from each size gives
the comparison $\min\{A,B\}<\min\{A,C\}$. This holds exactly
when $B<A$ and $B<C$, since the first minimum must be smaller
than both $A$ and $C$. Using $n=ts-d$, we obtain
\begin{align*}
A>B &\quad\Longleftrightarrow\quad n-2>(t+1)(s-2)
    \quad\Longleftrightarrow\quad d\le 2t-s-1,\\
C>B &\quad\Longleftrightarrow\quad n>t(s-1)
    \quad\Longleftrightarrow\quad d\le t-1.
\end{align*}
Together these give the second row of the table.

\medskip
{\bf Connectivity $3$.}
For $s=3$, the edge minimum is $2n-2$. Its excess over
$\ceil{3n/2}$ is $\lfloor n/2\rfloor-2$, which is zero at
$n=4,5$ and positive for $n\ge6$. The vertex minimum equals
$\ceil{3n/2}$ except at even orders $n>4$ with $6\nmid n$,
where it is one greater. Those orders start at $n=8$, so the
excess is at least two and the inequality remains strict.
For $s=4$, the vertex minimum is $\ceil{3n/2}$ and the edge
minimum is one greater exactly at odd orders $n\ge9$.
For $s\ge5$ both minima are $\ceil{3n/2}$.

\medskip
{\bf Higher connectivity.}
For $k\ge4$ both minima are $\ceil{kn/2}$.
\hfill$\Box$

\section{Maximum diameter under the edge condition}\label{sec:edge-diameter}

\begin{theorem}\label{thm:edge-diameter}
Let $k, n, s$ be integers with $1\le k\le n-1$ and $3\le s\le n$, set $h=\lceil s/2\rceil$
and let $d(k,n,s)$ denote the maximum diameter of a $k$-connected graph
of order $n$ in which every edge lies on an $s$-cycle.
Then
$$
d(k,n,s)=
\begin{cases}
\displaystyle 1+\left\lfloor\frac{n-2}{k}\right\rfloor, & k\ge2,\\[7pt]
\displaystyle\left\lfloor\frac{h(n-1)}{2h-1}\right\rfloor,
& k=1.
\end{cases}
$$
The maximum is attained by a unique graph exactly
for the triples listed below.

\smallskip
\begin{center}
\begin{tabular}{@{}ll@{}}
\toprule
Conditions & Unique extremal graph \\
\midrule
$n=3$ or $k=n-1$ & $K_n$ \\
$k=2$, $n=4$, $s=3$ & The diamond \\
$k=2$, $n=4$, $s=4$ & $C_4$ \\
$k=1$, $s=3$, $n\equiv1\pmod3$ & A chain of $(n-1)/3$ diamonds \\
$k=1$, $s=4$, $n\equiv1\pmod3$ & A chain of $(n-1)/3$ copies of $C_4$ \\
\bottomrule
\end{tabular}
\end{center}
In each of the last two rows, take the indicated copies in a linear
order and choose an ordered pair of vertices at distance two in each copy. Identify the
second vertex of each pair with the first vertex of the next pair.
The resulting copies are the blocks of the chain.
\end{theorem}

\subsection{The layer bound and diameters one and two}\label{sec:edge-diameter-layers}

Let $G$ be $k$-connected of order $n$. Choose vertices $x,y$ at
distance $d=\diam(G)$. For each integer $i$ with $0\le i\le d$,
let
$$
L_i=\{v\in V(G):\dist_G(x,v)=i\}.
$$
We call $L_i$ the $i$th distance layer of $G$ with respect to $x$.
Thus $L_0=\{x\}$ and $y\in L_d$. Every edge has both endpoints
in the same layer or in two consecutive layers, by the triangle
inequality for distance.
For $1\le i<d$, deleting $L_i$ separates $x$ from $y$, so
$|L_i|\ge k$. Counting $x,y$ and these inner layers gives
$$
n\ge 2+k(d-1).
$$
For $k\ge2$, it follows that
$$
d\le 1+\left\lfloor\frac{n-2}{k}\right\rfloor.
$$
Set
$$
D=1+\left\lfloor\frac{n-2}{k}\right\rfloor.
$$
Thus $d=\diam(G)\le D$, and throughout the remainder of this
section $d$ denotes the actual diameter of $G$, whereas $D$ denotes
the upper bound above.

If $D=1$, then $k=n-1$ and the layer bound gives
$\diam(G)\le1$. The minimum degree is at least $k$, so
$G=K_n$. If $D=2$, the layer bound gives $\diam(G)\le2$.
If $n=4$ and $D=2$, the following argument works for any
$k\le2$. When $s=3$, a connected graph of order four with every
edge in a triangle must contain at least two distinct triangles.
Indeed a single triangle leaves an edge incident with the fourth
vertex uncovered. The union of two triangles on four vertices is
a diamond, and adding its missing edge gives diameter one.
The diamond itself has diameter two and qualifies. When $s=4$,
the graph contains a spanning $4$-cycle. If just one diagonal
is present, it belongs to no $4$-cycle, since a $4$-cycle through
one diagonal requires the other. With both diagonals the diameter
is one. Thus $C_4$ is the unique admissible graph of diameter two
in this case.

Suppose $D=2$ and $n\ge5$. We give two extremal graphs, one formed
from $K_n$ by deleting one edge, the other by deleting two disjoint
edges. Each is $(n-2)$-connected because on any set of at least
three vertices every nonadjacent pair has a common neighbor in the
set. Each has diameter two. To check cycle coverage, fix a
remaining edge $e$ and choose five vertices including its endpoints.
On these vertices the missing pairs form a matching. If there is
one missing pair, delete a second pair disjoint from it and
different from $e$. There are three candidate pairs among the
vertices outside the missing pair. Thus it suffices to check $K_5$
and $K_5$ with two disjoint edges deleted.

The latter consists of a $4$-cycle with one vertex
adjacent to all four of its vertices. Each edge of the $4$-cycle
lies in cycles of lengths three, four and five, obtained by using
the central vertex with that edge, using the $4$-cycle, and using
the central vertex with a spanning path of the $4$-cycle through
the edge, respectively. Each edge from the central vertex to a
vertex $v$ of the $4$-cycle is covered by using a path of length
one, two or three in the $4$-cycle starting at $v$ and closing it
through the central vertex.

To get longer cycles through $e$, begin with the $5$-cycle just
constructed. An unused vertex has at most one nonneighbor, so at
most two edges of the current cycle are incident with a
nonneighbor. Choose a cycle edge different from these edges and
from $e$. Subdivide this edge by inserting the unused vertex.
This lengthens the cycle, retains $e$, and can be repeated up to
length $n$. Thus both graphs qualify for every $s$. Since
$k\le n-2$ in the range $D=2$, they prove attainment and
nonuniqueness.

\subsection{\texorpdfstring{Attaining the layer bound when $k\ge2$ and $D\ge3$}{Attaining the layer bound when k >= 2 and D >= 3}}
\label{sec:layers}

Take disjoint layers $L_0,\ldots,L_D$, with the first and last
of size one and each inner layer of size at least $k$, summing
to $n$. Such sizes exist by the definition of $D$. Let $H$ be
the graph obtained by making each layer a clique and adding
all edges between consecutive layers. An edge between consecutive
layers is called a cross edge.

For any graph $J$, let $J_s$ have vertex set $V(J)$ and consist of
exactly the edges of $J$ that lie on an $s$-cycle of $J$. Every
such cycle survives in $J_s$, so every edge of $J_s$ lies on an
$s$-cycle. We show that $H_s$ retains every cross edge of $H$.

Fix a cross edge $e$ and let $\ell=\min\{D,\lfloor s/2\rfloor\}$.
Choose an interval of $\ell+1$ consecutive layers containing
both endpoints of $e$ in its layers. If $\ell=D$, this interval
contains all $n$ vertices. Otherwise $\ell=\lfloor s/2\rfloor$,
and the interval contains at least $\ell$ inner layers of $H$,
so it has at least $2\ell+1\ge s$ vertices. If $\ell=1$, then
$s=3$ and a triangle through $e$ is obtained by taking a third
vertex from the interval.

For $\ell\ge2$, choose one vertex at each end of the interval
and two in each interior layer, for a total of $2\ell$ vertices.
Include both endpoints of $e$ among the chosen vertices and
then select any additional vertices in the interval to reach
$s$. In each interior layer, partition the chosen vertices into
two nonempty ordered lists. The first lists concatenate into one
path along the layers, and the second lists concatenate into
another. At each end layer, the chosen vertices form a path
joining the two paths from the interior. This end path may be a
single vertex. The result is a simple cycle that uses all $s$
chosen vertices and has exactly two cross edges at each boundary
of the interval. It can include $e$ by placing its endpoints
in the corresponding terminal positions at one crossing of its
boundary. At a singleton end of the interval, its vertex serves
both crossings. All the needed adjacencies exist in $H$.

After deletion of fewer than $k$ vertices all inner layers
remain nonempty. Because $D\ge3$, there are at least two
consecutive inner layers. The complete joins between consecutive
layers connect all surviving vertices. Hence $H_s$ is
$k$-connected, as it contains all these cross edges. Its two
end vertices have distance at least $D$, since no edge skips a
layer. The layer bound gives distance exactly $D$ and shows
$\diam(H_s)=D$.

\subsection{\texorpdfstring{Nonuniqueness for $k\ge3$ and $D\ge3$}{Nonuniqueness for k >= 3 and D >= 3}}

In the preceding construction, delete one cross edge $uv$
between two inner layers $U,V$ of $H$, and write $J=H-uv$.
We claim that $J_s$ retains every cross edge of $J$.

Fix an arbitrary cross edge $e$ of $J$. By Section~\ref{sec:layers},
there is an $s$-cycle in $H$ of the specified form containing $e$.
If this cycle avoids $uv$, it already lies in $J$. If it uses $uv$,
we can relabel vertices in $U$ or $V$ to remove $uv$ from the cycle
while retaining $e$. If $e$ is at another boundary, at least
one of $U,V$ contains neither endpoint of $e$. In that layer
interchange the endpoint of $uv$ with a vertex that is not a
neighbor of the other endpoint along the cycle. This is
possible because the layer has at least three vertices and the
cycle gives a vertex at most two neighbors. If $e$ is in the
same boundary and shares an endpoint with $uv$, keep that
endpoint fixed and do the same swap in the opposite layer.
The other endpoint of $e$ is already a cycle neighbor of the
fixed vertex, so it is not moved. If $e$ is disjoint from $uv$
and crosses the same boundary, $e$ and $uv$ are the only two
cross edges of the cycle at that boundary. Swap $v$ with a
vertex of $V$ distinct from $v$ and from the endpoint of $e$
in $V$. Since $uv$ was the only crossing at $u$ in that
boundary on the cycle, the new cycle avoids $uv$ and retains
$e$. These swaps take place in the full graph $H$, where any
permutation within a layer preserves adjacency. The resulting
cycle belongs to $J$.

The cross edges alone still give $k$-connectivity after this
deletion. Indeed, delete any set of fewer than $k$ vertices from
the original cross-edge graph. This graph remains connected, as
shown in Section~\ref{sec:layers}. If both endpoints of $uv$ survive,
we show that $uv$ lies on a cycle in the surviving cross-edge
graph. If $U$ and $V$ each have at least two surviving vertices,
a $4$-cycle across them suffices. If, say, $U$ has just one
surviving vertex, all the vertex deletions were spent in $U$,
since $|U|\ge k$. The other neighboring layer of $V$ survives
and is completely joined to $V$. A second vertex $v'$ of $V$
and a vertex $w$ of that neighboring layer give the cycle
$u,v,w,v',u$. The case of a singleton in $V$ follows by
interchanging the two roles. Thus removing $uv$ preserves
connectivity after the vertex deletions. It follows that $J_s$
is $k$-connected. The end vertices of the layering still give
diameter $D$. Since $H_s$ contains $uv$ and $J_s$ is a subgraph
of $H_s$ omitting it, the two admissible graphs have different
numbers of edges.

\subsection{\texorpdfstring{Nonuniqueness for $k=2$ and $n\ge6$}{Nonuniqueness for k=2 and n >= 6}}

In this case $D=\lfloor n/2\rfloor\ge3$. First let $n=2D$.
Use layers $L_0,\ldots,L_D$ with singleton endpoints and two vertices
in each inner layer. Take all cross edges. In the constructions
below a {\it rung} means the edge within a two-vertex layer.
The cross edges alone have a spanning cycle: take both edges
at each singleton end, and at each boundary between inner layers
choose a perfect matching. These matchings form two paths
between the singleton endpoints. This argument also gives a spanning
cycle if one inner join is replaced by a perfect matching or
by the three-edge graph obtained by deleting one edge of that
join. Consequently every graph below that retains these specified
cross edges is $2$-connected.

\subsubsection{\texorpdfstring{Even order and even $s$}{Even order and even s}}

Let $s=2r$. The graph with only the cross edges qualifies.
To include a prescribed cross edge, choose an interval of
$r$ steps containing its boundary. Use one vertex at each
end and both vertices in every interior layer to form a cycle
along the two paths, assigning the required edge to one of
them. If $s<n$, then $2\le r\le D-1$. For a second graph add
the two rungs at layers $1$ and $r$. They share an $s$-cycle
using both vertices of each of $L_1,\ldots,L_r$, with the rungs
joining the two paths at both endpoints. All previous $s$-cycles
remain. If $s=n$, take $C_n$ as the second graph. Its diameter
is $D$ and every edge lies on the spanning cycle. The layered
graph contains a spanning cycle and also has a vertex of degree
at least three, so it has more edges than $C_n$.

\subsubsection{\texorpdfstring{Even order and $s=3$}{Even order and s=3}}

Add a rung in every inner layer. Each rung is in a triangle
through a vertex of a neighboring layer, and every cross edge
is in a triangle using a rung. For a second graph delete
one of the four cross edges between $L_1$ and $L_2$. Each of
the three remaining edges at this boundary shares an endpoint
with another one, so it belongs to a triangle through the
rung joining their other endpoints. Both rungs at this
boundary still have triangles through their other neighboring
layers. All other boundaries are untouched. Thus the second
graph also qualifies and has one fewer edge.

\subsubsection{\texorpdfstring{Even order and odd $s\ge5$}{Even order and odd s >= 5}}

Write $s=2r+1$, so $2\le r<D$. Let $F$ consist of all cross
edges and one rung in every inner layer. Let $F'$ be obtained
by replacing the complete join between $L_1$ and $L_2$ by a
perfect matching. We use $F_s$ and $F'_s$, retaining the edges
on $s$-cycles of the respective graphs.

For either graph and any prescribed cross edge that it contains,
choose an interval of $r$ steps containing that edge's boundary.
Form a cycle using both vertices of each interior layer, both
vertices and the rung at one end layer, and one vertex at the
other end layer. If the matching boundary is the first or last
boundary of the interval in $F'$, use the rung in the end layer
incident with that boundary. This end layer is $L_1$ or $L_2$ and is
therefore an inner layer of the original layering. Since $r\ge2$, the
matching boundary cannot be both the first and the last boundary of
the interval. In all other cases we can use
a rung at either end of the interval that is an inner layer
of the original layering. Such an end exists since $r<D$.

With these choices, both vertices at each side of the matching
boundary are used whenever the interval includes it. Use its
matching as the two crossings there. At every full boundary
with two vertices on both sides, choose a matching that
includes the prescribed edge if that is its boundary. At the
single-vertex end include both edges to the next layer,
choosing its vertex to fit the prescribed edge when necessary.
The two paths close using the rung and the single-vertex end.
This gives a cycle of length $2r+1$ through the prescribed
edge. Thus all the cross edges of each graph survive in
$F_s$ or $F'_s$, respectively. Both graphs are $2$-connected
by the spanning-cycle argument above. The latter misses two
cross edges of the former and is a subgraph of it, so their
edge counts differ.

In all three even-order cases the layered graphs have diameter
exactly $D$, by the distance between the first and last layer
and the general upper bound. Each has a vertex of degree
exactly two in a singleton end layer. The alternative $C_n$
also has such a vertex.

\subsubsection{Odd order}

Let $n=2D+1$ and first suppose $s<n$. Take the two even-order
examples on $2D$ vertices for the same $s$. In each, choose a
vertex $x$ of degree two and add a vertex $x'$ with the same
neighbors as $x$ and with no edge to $x$. The new graph is
$2$-connected. If $x'$ is removed, the original graph remains.
If any original vertex is removed, the surviving original
graph is connected and $x'$ has a surviving neighbor. Each
new edge lies on an $s$-cycle obtained by substituting
$x'$ for $x$ in a cycle through the corresponding original
edge. Distances among original vertices are unchanged, since
a walk between them using $x'$ can replace $x'$ by $x$.
Thus the diameter remains $D$ by the layer bound for order
$2D+1$. Each graph gains two edges, so their sizes remain
different.

Finally let $s=n=2D+1$. Use $C_n$ and the graph with two
vertices in $L_0$ and in each inner layer, one vertex in
$L_D$, all cross edges, and a rung at $L_0$. Two paths along
these layers close at the rung and at the single vertex
of $L_D$ to give a Hamilton cycle. Any cross edge can be
included by choosing the matchings between the successive
two-vertex layers, and the rung lies in this cycle. Thus
the graph is admissible and $2$-connected. Its end layers
give distance $D$, and its diameter is $D$ by the upper
bound. Its vertices in $L_0$ have degree three, so it has
more edges than $C_n$.

This completes the proof for $k\ge2$. In particular, for
$k=2$ the maximum on $m$ vertices is $\lfloor m/2\rfloor$.
For every $m\ge5$ and every $s\le m$ we have constructed two
such admissible graphs with different numbers of edges.

\subsection{\texorpdfstring{The case $k=1$}{The case k=1}}

The \emph{block--cut tree} of a connected graph $G$ has a node for
each block and a node for each cut vertex. Its edges join the node
for a block $B$ to the node for a cut vertex $z$ whenever $z\in V(B)$.
Represent each cut vertex of $G$ by its own node and each other
vertex of $G$ by the node for its unique block.

\begin{lemma}\label{lem:chain}
Let $G$ be a connected graph of order $n$ with every edge on an $s$-cycle,
and let $x,y$ be distinct vertices of $G$. Let $B_1,\ldots,B_b$
be the blocks encountered, in order, on the unique path in the
block--cut tree between the nodes representing $x$ and $y$.
Let $a_0=x$ and $a_b=y$, and, for
$1\le i<b$, let $a_i$ be the cut vertex shared by $B_i$ and
$B_{i+1}$. Write $m_i=|B_i|$. Then
$$
\dist_G(x,y)=\sum_{i=1}^b\dist_{B_i}(a_{i-1},a_i),
\qquad
m_i\ge s,
\qquad
\sum_{i=1}^b(m_i-1)\le n-1.
$$
If equality holds in the last inequality, every block of $G$
lies on this path; equivalently, $G$ is the chain of
$B_1,\ldots,B_b$, joined successively at
$a_1,\ldots,a_{b-1}$.
\end{lemma}

{\bf Proof.}
Every edge of $G$ lies on a cycle, so there are no cut edges.
Thus every block is a $2$-connected graph, and all its edges
lie on $s$-cycles within the block. Each block consequently
has at least $s$ vertices.

Every $(x,y)$-path passes in order through the cut vertices
between $B_1,\ldots,B_b$ in the block--cut tree. Its portion
in each block joins the corresponding pair of consecutive
cut vertices, with $x$ and $y$ used at the two endpoints. Thus the
distance is the sum of the block distances.

To obtain $G$, start with any block and add the remaining blocks
in order of increasing distance from it in the block--cut tree.
Each new block $B$ meets the preceding union in a single vertex,
the cut vertex adjacent to $B$ on the tree path toward the initial
block. Thus the sum of $|B|-1$ over all blocks $B$ is $n-1$.
Restricting the sum to the
blocks on the tree path proves the bound. Equality forces
every block onto that path, so the whole graph is the
successive chain of the indicated blocks.
\hfill$\Box$

Let $G$ be any connected graph of order $n$ satisfying the edge
condition. Let $h=\lceil s/2\rceil$, so that $p=2h-1$ is the smallest odd
integer at least $s-1$. A block of order $m\ge s$
has diameter at most $\lfloor m/2\rfloor$. Moreover,
$$
\left\lfloor\frac m2\right\rfloor
\le \frac{h}{2h-1}(m-1),
$$
with equality exactly at $m=2h$. For odd $m$ the left side
is $(m-1)/2$, so the bound is strict. For even $m$, the ratio
of the left side to $m-1$ is $1/2+1/(2(m-1))$, which is
at most $1/2+1/(2p)=h/(2h-1)$, with equality at $m-1=p$.
Apply Lemma~\ref{lem:chain} to a diametral pair and sum over
its blocks. We obtain
$$
\diam(G)\le\left\lfloor\frac{h(n-1)}{2h-1}\right\rfloor
=\left\lfloor\frac{n-1+\lfloor (n-1)/p\rfloor}{2}\right\rfloor.
$$
Since $G$ was arbitrary, this is also an upper bound on $d(1,n,s)$.
For the last equality, replacing $(n-1)/p$ by its integer part
subtracts less than $1/2$ after dividing by two, and the
resulting value is an integer or a half-integer.

For attainment, write $n-1=qp+t$ with $0\le t<p$. If $q=0$, then
$s$ is odd and $n=s$, because $s-1\le n-1<p$. A single $2$-connected
extremal graph of order $n$ then attains the bound $\lfloor n/2\rfloor$.
If $q\ge1$, take $q-1$ extremal $2$-connected graphs of order
$2h$ and one of order $2h+t$, with the same edge coverage condition. Choose a diametral pair in each graph and identify
successive designated vertices to form a chain. Its order is
$1+qp+t=n$ and every edge retains its $s$-cycle. A path between
the unglued designated endpoints must pass through the shared cut vertices
in order, so its distance is the sum of the diameters of the
blocks. This is
$$
(q-1)h+\left\lfloor\frac{2h+t}{2}\right\rfloor
=qh+\lfloor t/2\rfloor
=\left\lfloor\frac{n-1+q}{2}\right\rfloor.
$$
This is the required diameter.

Whenever the constructed chain has a block of order at least
five, we can choose between the two $2$-connected extremal
graphs of that order having different edge counts. The same
attainment argument works with either choice, and the new chains
have different edge counts. This gives nonuniqueness for all
$s\ge5$. For $s=3$ or $4$, it also gives nonuniqueness when
$n-1=3q+t$ with $q\ge1$ and $t>0$, because the last block has
order $4+t$. If $q=0$ and $s\in\{3,4\}$, then $n=s=3$, and
the only graph is the triangle.

It remains to prove uniqueness for $s=3$ or $4$ and $n-1=3q$.
Here $h=2$ and the upper bound without rounding is $2q$.
An extremal graph must have equality in the block-order
bound and in the diameter bound for every block. Thus all
blocks have order four, and the graph is the chain of the
$q$ blocks given by Lemma~\ref{lem:chain}. Each block has
diameter two and contributes distance two between its
designated vertices. By the order-four classification, each
block is a diamond when $s=3$ and a $4$-cycle when $s=4$.
In a diamond the only unordered pair at distance two is the
pair of nonadjacent vertices, which are interchangeable by
an automorphism. In a $4$-cycle all ordered pairs at distance
two are equivalent under automorphisms. Therefore all choices
of the designated pairs give isomorphic chains. This proves
the remaining assertions of Theorem~\ref{thm:edge-diameter}.
\hfill$\Box$

\section{Maximum diameter under the vertex condition}\label{sec:vertex-diameter}

\begin{theorem}\label{thm:vertex-diameter}
Let $k, n, s$ be integers with $1\le k\le n-1$ and $3\le s\le n$, set $h=\lceil s/2\rceil$
and let $\dv(k,n,s)$ denote the maximum diameter of a $k$-connected graph
of order $n$ in which every vertex lies on an $s$-cycle.
Then
$$
\dv(k,n,s)=
\begin{cases}
\displaystyle\left\lfloor\frac n2\right\rfloor+
\left\lfloor\frac{n+1}{2h}\right\rfloor-1,& k=1,\\[6pt]
\displaystyle 1+\left\lfloor\frac{n-2}{k}\right\rfloor,& k\ge2.
\end{cases}
$$
The extremal graph is unique exactly in the
following cases.

\smallskip
\begin{center}
\begin{tabular}{@{}ll@{}}
\toprule
Conditions & Unique extremal graph \\
\midrule
$n=3$ or $k=n-1$ & $K_n$ \\
$(k,n,s)=(2,4,3)$ & The diamond \\
$k=1$, $s=3$, $4\mid n$ & A chain of $n/4$ diamonds joined by cut edges \\
\bottomrule
\end{tabular}
\end{center}

In the last row, give each diamond an ordered pair of its nonadjacent
vertices, and join the second vertex of each pair to the first of
the next pair by a cut edge. The diamonds are disjoint.
\end{theorem}

\subsection{\texorpdfstring{The case $k\ge2$}{The case k >= 2}}

Let $G$ be any admissible $k$-connected graph of order $n$.
The layer bound from Section~\ref{sec:edge-diameter-layers} gives
$$
\diam(G)\le D=1+\left\lfloor\frac{n-2}{k}\right\rfloor.
$$
Each graph satisfying the edge condition also satisfies the vertex
condition, since every vertex is incident with an edge.
Theorem~\ref{thm:edge-diameter} therefore gives attainment of
$D$ and nonuniqueness outside its listed cases for $k\ge2$.

If $k=n-1$, the minimum degree forces $K_n$. If $n=3$, the
vertex condition forces $K_3$. For $(k,n,s)=(2,4,3)$, two
distinct triangles are needed to cover all four vertices.
Their union is a diamond, and adding its missing edge would
reduce the diameter to one. For $(k,n,s)=(2,4,4)$ both $C_4$
and the diamond contain a spanning $4$-cycle and have diameter
two, giving nonuniqueness.

In particular, for $2$-connected graphs of order $m\ge s$ the
maximum is $\lfloor m/2\rfloor$. For every $m\ge5$ the constructions
in Section~\ref{sec:edge-diameter} give two such graphs with different
numbers of edges, and so do $C_4$ and the diamond when $m=s=4$.

\subsection{\texorpdfstring{The case $k=1$}{The case k=1}}

\subsubsection{An upper bound from singleton layers}

Let $G$ be connected and satisfy the vertex condition. Take a
diametral pair $x,y$, write $d=\dist_G(x,y)$, and let $L_i$ be the
layer at distance $i$ from $x$, for $0\le i\le d$. Call a layer
{\it singleton} if it consists of one vertex. If a layer is a
singleton, no cycle can contain vertices on both sides of it.
Indeed, every path between the two sides passes through the
singleton vertex, while deleting that vertex from a cycle
leaves a connected path.

List the indices of the singleton layers in increasing order, and
append $d$ if $L_d$ has more than one vertex. Since $L_0=\{x\}$,
the resulting list has the form $0=i_0<i_1<\cdots<i_{\ell}=d$.
For each $1\le j\le\ell$, take the interval of layers
$L_{i_{j-1}},\ldots,L_{i_j}$. Two consecutive intervals share
precisely the singleton layer at their common endpoint. The span of
the $j$th interval is $i_j-i_{j-1}$, so the sum of the spans of all
the intervals is
$$
\sum_{j=1}^{\ell}(i_j-i_{j-1})=i_{\ell}-i_0=d.
$$

An interval consisting of two adjacent singleton layers gives
one edge, which is a cut edge because it is the only edge across
that boundary. In every other interval there is an interior
layer, or a final nonsingleton layer, from which we can choose
a vertex whose $s$-cycle is confined to the interval by the
singleton boundaries. Thus each such interval has order at
least $s$, where the order is the total number of vertices in
its layers. Write $t$ for the number of intervals of order
at least $s$, with orders $m_1,\ldots,m_t$, and write $b$ for
the number of cut edge intervals. A cut edge interval cannot be
first or last, since the extremal layer vertex would have
degree one. Two cut edge intervals cannot be consecutive, since
their common vertex would be incident only with the two
cut edges and hence lie on no cycle. Therefore $t\ge1$ and
$b\le t-1$.

In an interval of order $m_i$ and span $\ell_i$, the two end
layers have at least one vertex each and the $\ell_i-1$
interior layers have at least two each. Consequently
$\ell_i\le\lfloor m_i/2\rfloor$. Counting the vertices in all
intervals, and then summing their spans, gives
$$
n-1=\sum_{i=1}^t(m_i-1)+b,\qquad
d\le\sum_{i=1}^t\left\lfloor\frac{m_i}{2}\right\rfloor+b.
$$
Let $c=t-1-b\ge0$ and let $u$ be the number of odd orders $m_i$.
Then $\sum_i m_i=n+c$, and the diameter bound gives
$$
2(d+1)\le n+2t-c-u.
$$
Also set $p=2h=2\lceil s/2\rceil$. Since $m_i\ge s\ge p-1$,
an even $m_i$ is at least $p$ and an odd $m_i$ is at least $p-1$.
Hence $n+c\ge pt-u$. Combining these inequalities yields
$$
d+1\le\left\lfloor\frac n2\right\rfloor+t,\qquad
d+1\le n-(h-1)t.
$$

Write $n=pq+r$ with $0\le r<p$. If $t\le q$, the first
inequality gives $d+1\le \lfloor n/2\rfloor+q$. If $t\ge q+1$,
the second gives
$$
d+1\le n-(h-1)(q+1)
=\left\lfloor\frac n2\right\rfloor+q
 +\left\lceil\frac r2\right\rceil-h+1.
$$
Here $\lceil r/2\rceil-h+1$ is at most zero for $r\le p-2$,
and equals one for $r=p-1$. Since
$\lfloor(n+1)/p\rfloor$ is $q$ for $r\le p-2$ and $q+1$ for
$r=p-1$, and $d=\diam(G)$, we obtain the explicit bound
$$
\diam(G)\le\left\lfloor\frac n2\right\rfloor+
\left\lfloor\frac{n+1}{2h}\right\rfloor-1.
$$
Since $G$ was arbitrary, this proves the claimed upper bound
on $\dv(1,n,s)$.

\subsubsection{Constructions attaining the bound}

Take pairwise disjoint $2$-connected graphs $B_1,\ldots,B_t$ from
the preceding constructions. For $1\le i\le t$, let $m_i=|B_i|\ge s$
and choose vertices $a_i,b_i$ at distance
$\diam(B_i)=\lfloor m_i/2\rfloor$ in $B_i$. For each $i<t$,
either add the edge $b_i a_{i+1}$ or identify $b_i$ with $a_{i+1}$.
Each added edge is a cut edge, and each identified vertex is a cut
vertex of the resulting chain $G$. Thus $B_1,\ldots,B_t$ are
precisely the $2$-connected blocks of $G$. Its other blocks are
the cut edges together with their endpoints. Every vertex lies on
an $s$-cycle in at least one $B_i$.

Let $b$ be the number of joining cut edges. Every $(a_1,b_t)$-path
must traverse each $B_i$ from $a_i$ to $b_i$ in order and use
every joining cut edge. Conversely, joining shortest $(a_i,b_i)$-paths
in the blocks by the prescribed cut edges and identifications gives
an $(a_1,b_t)$-path. Hence
$$
\dist_G(a_1,b_t)=\sum_{i=1}^t\diam(B_i)+b.
$$

If $q\ge1$ and $r\le p-2$, take $q-1$ $2$-connected blocks of order $p$ and
one of order $p+r$, all joined by cut edges. This gives order $n$
and the desired end-to-end distance
$$
qh+\left\lfloor\frac r2\right\rfloor+q-1
=\left\lfloor\frac n2\right\rfloor+
 \left\lfloor\frac{n+1}{p}\right\rfloor-1.
$$
If $q\ge1$ and $r=p-1$, use $q+1$ $2$-connected blocks of order $p$ with one
identification and $q-1$ cut edges. This gives order $p(q+1)-1=n$
and distance $(q+1)h+q-1$, which is again the upper bound.
Finally, if $q=0$, then $n=s=p-1$ is odd, and a single
$2$-connected graph of order $n$ attains the bound
$\lfloor n/2\rfloor$.

\subsubsection{\texorpdfstring{Uniqueness for $k=1$}{Uniqueness for k=1}}

If $s\ge4$, every $2$-connected block of the constructed chain has
order at least four. For any such block, the
$2$-connected result provides two choices of the same order
and same diameter with different numbers of edges, including
$C_4$ and the diamond when the order is four. Either choice
gives an extremal chain, and their total edge counts differ.
Thus there is no unique extremal graph for $s\ge4$.

Now set $s=3$, so $p=4$ and $n=4q+r$. If $q=0$, then $n=3$
and the graph is $K_3$. If $r=1$ or $2$, the attainment
construction has a $2$-connected block of order $4+r\ge5$, so replacing it
as above proves nonuniqueness. If $r=3$ and $q\ge1$, compare
the chain of $q+1$ diamonds with one identification and $q-1$
cut edges to a chain of $q$ diamonds and one triangle, joined
entirely by cut edges. The latter has diameter $2q+1+q=3q+1$,
the stated maximum. The two edge counts are $6q+4$ and
$6q+3$, respectively.

It remains to consider $s=3$ and $n=4q$. The maximum is
$3q-1$. Use the layer intervals from a diametral pair in
an extremal graph. The two upper bounds on $d+1$ show
that $t=q$. For $t<q$ the first would give $d+1<3q$, and
for $t>q$ the second would do so. Now
$2(d+1)\le n+2t-c-u$ forces $c=u=0$. Thus $b=q-1$ and
the $q$ intervals of order at least three all have order
four, since they are even and their orders sum to $4q$.
They are separated by single cut edge intervals. Equality
in the bound on the sum of the spans forces each
four-vertex interval to have span two. Its layers have
sizes $1,2,1$. The only possible exception to having
singleton endpoints would be the final interval, but it would
then have at least five vertices for span two.

Each of the two singleton vertices in a four-vertex interval
lies in a triangle in that interval. A cycle cannot use the
cut edges to the other intervals. The singleton vertices are
nonadjacent, because their layers differ by two. A triangle
through either singleton vertex must therefore use both
vertices in the middle layer. This forces all five edges of
the diamond and accounts for all edges possible within the
interval. Consecutive diamonds are joined by a single cut edge
between their singleton end layers. Thus the graph is a chain
of $q$ disjoint diamonds with cut edges attached at the
nonadjacent pair in each diamond. These two vertices are
interchangeable by an automorphism of the diamond, so all
allowable choices of attachment give isomorphic graphs.
This completes the proof of Theorem~\ref{thm:vertex-diameter}.
\hfill$\Box$

\section{Comparison of the maximum diameters}\label{sec:compare-diameters}

\refstepcounter{comparison}\label{rem:diameters}{\bf Remark~\thecomparison.}
Let $h=\lceil s/2\rceil$. The inequality $\dv(k,n,s)>d(k,n,s)$
holds exactly when $k=1$ and one of the following conditions holds.
\begin{enumerate}
\item $n$ is even, $n\ge4h$, and $n\ne6h-2$.
\item $n$ is odd, $n\ge6h-1$, and $n\ne8h-3$.
\end{enumerate}
For every other admissible triple, the two maximum diameters are equal.

{\bf Proof.}
Theorems~\ref{thm:edge-diameter} and~\ref{thm:vertex-diameter}
give the same formula for $k\ge2$. For $k=1$, write
$n=2m-\epsilon$ with $\epsilon\in\{0,1\}$ and let $m=qh+r$ with
$0\le r<h$. The formulas give
$$
\dv(1,n,s)-d(1,n,s)
=q-1-\epsilon
 -\left\lfloor\frac{m-h(1+\epsilon)}{2h-1}\right\rfloor.
$$
This difference is positive exactly when
$$
r<(h-1)(q-1-\epsilon).
$$
Since $h\ge2$, the inequality holds for no remainder when
$q<2+\epsilon$, for $0\le r<h-1$ when $q=2+\epsilon$, and
for all remainders when $q>2+\epsilon$. Substituting
$n=2(qh+r)-\epsilon$ gives the two stated ranges.
As the edge condition implies the vertex condition, the
difference is always nonnegative, so it vanishes in all
remaining cases.
\hfill$\Box$

\section*{\normalsize Declaration of AI Use}

ChatGPT was used to assist in developing the proofs. The author independently verified all mathematical arguments,
wrote the paper, and takes full responsibility for its content.

\vskip 5mm
{\bf Acknowledgements.} This research was supported by NSFC grant 12271170 and by grant 22DZ2229014 from the Science and Technology Commission of Shanghai Municipality.

{\bf Statements and Declarations}

The author has no relevant financial or non-financial interests to disclose.
\end{document}